\documentclass[11pt,twoside]{article}
\newcommand{\preprint}{} 

\usepackage{enumerate}
\usepackage{enumitem}
\usepackage{latexsym,booktabs}
\usepackage{amsmath,amssymb,amsfonts}
\usepackage{commath,mathtools}

\usepackage{algorithm}
\usepackage{algpseudocode}
\usepackage{listings}
\usepackage{graphicx}
\usepackage{subcaption}
\usepackage{xcolor}
\usepackage{dsfont}
\usepackage{url}
\usepackage{titlesec}
\usepackage{arydshln}
\usepackage{tcolorbox}
\usepackage[figuresleft]{rotating}

\usepackage[maxbibnames=99,maxcitenames=2,style=ext-numeric,backend=biber,sorting=ynt,sortcites=true,giveninits=true,bibencoding=utf8,natbib=true]{biblatex}

\usepackage{hyperref}
\hypersetup{colorlinks=true, linkcolor=blue, anchorcolor=black, citecolor=blue,urlcolor=blue,breaklinks=true}

\ifdefined \preprint	\usepackage[left=1.25in,right=1in,top=1in,bottom=1in]{geometry}
	\usepackage{setspace}
	\usepackage[title]{appendix}
    
	\usepackage[nameinlink]{cleveref}
	\crefname{equation}{}{} 
	\crefname{section}{\textsection}{\textsection}
	\crefformat{section}{\textsection #2#1#3}
	\Crefname{observation}{Observation}{Observations}
    \Crefname{assumption}{Assumption}{Assumptions}
	\Crefname{claim}{Claim}{Claims}
	
	\AtBeginEnvironment{appendices}{\crefalias{section}{appendix}\crefalias{subsection}{appendix}}
	\Crefname{secinapp}{Appendix}{Appendices}
	
	\usepackage{amsthm}
	\usepackage{thmtools, thm-restate}

	\declaretheorem{lemma,proposition,corollary}
	
	\declaretheorem{remark,example}[style=remark]
	\declaretheorem{definition,assumption}[style=definition]
\else\ifdefined \springer
\fi
\fi	

\newcommand{\MyTitle}{}

\newcommand{\MyRuntitle}{}
\newcommand{\MyAbstract}{}
\newcommand{\MyKeywords}{}
\newcommand{\MySubjclass}{}
\newcommand{\MyDate}{}

\newcommand{\setvalue}[2]{
    \ifdefined #1
        \renewcommand{#1}{#2}
    \else
        \newcommand{#1}{#2}
    \fi
}

\renewbibmacro{in:}{\ifentrytype{article}{}{\printtext{\bibstring{in}\intitlepunct}}}
\DeclareFieldFormat[article,inproceedings,periodical]{volume}{\bibstring{jourvol}~#1}
\DeclareFieldFormat[article,inproceedings,periodical]{number}{\bibstring{number}~#1} 

\DeclareFieldFormat[article,inbook,incollection,inproceedings,unpublished,misc]{titlecase:title}{\textup{\MakeSentenceCase*{#1}}} 
\DeclareFieldFormat[report]{title}{\textup{\mkbibquote{\MakeSentenceCase*{#1}}\isdot}}

\AtEveryBibitem{
    \ifentrytype{article}{\clearfield{url}\clearfield{language}\clearfield{publisher}}{}
    \ifentrytype{book}{\clearfield{doi}}{\clearfield{publisher}}
    \ifentrytype{incollection}{\clearfield{doi}}{}
    \ifentrytype{inproceedings}{\clearfield{doi}\clearname{editor}}{}
    \iffieldundef{volume}{}{\clearfield{doi}\clearfield{eprint}}
    \ifentrytype{unpublished}{\iflistundef{publisher}{}{\clearfield{url}}}{\clearfield{url}}
    \clearlist{language}
    \clearfield{isbn}
    \clearfield{issn}
    \clearfield{month}
}

\newcommand{\ZZ}{\mathbb{Z}}
\newcommand{\RR}{\mathbb{R}}
\newcommand{\st}{\text{ s.t. }}
\newcommand{\setfont}[1]{\mathcal{#1}}
\newcommand{\setX}{\setfont{X}}
\newcommand{\setY}{\setfont{Y}}
\newcommand{\setF}{\setfont{F}}
\newcommand{\setS}{\setfont{S}}
\newcommand{\setC}{\setfont{C}}
\newcommand{\zlb}{ \underline{z}}
\newcommand{\zub}{ \bar{z}}
\newcommand{\deltalb}{ \underline{\delta}}
\newcommand{\deltaub}{ \bar{\delta}}
\DeclareMathOperator{\conv}{conv}
\newcommand{\method}[1]{\textsf{#1}}

\renewcommand{\leq}{\leqslant}
\renewcommand{\geq}{\geqslant}

\newenvironment{romanenum}
    {\begin{enumerate}[label=(\roman*)]}
    {\end{enumerate}}

\setvalue{\MyTitle}{Closing the Optimality Gap in Mixed-Integer Optimization using Alternating Primal-Dual Search with First-Order Methods}
\setvalue{\MyRuntitle}{}
\setvalue{\MyAbstract}{
We study whether first-order convex optimization methods can contribute to closing the optimality gap of mixed-integer (convex) programs. Given valid lower and upper bounds on optimal value, possibly from an early-terminated branch-and-cut run,  we move the objective into the constraint system as one additional row and search for the smallest perturbation $\delta$ to the right-hand side of this new constraint that makes the augmented system feasible. This is equivalent to optimizing the original problem. A convex piecewise linear  infeasibility measure is used for our augmented system and it is optimized using two first-order methods. 
The first is an alternating projection method derived from the subgradient method and the second is a Frank-Wolfe method with Nesterov smoothing over an integer set to which cuts are added. 
We then compare three strategies for locating the optimal $\delta$: a one-dimensional interval search on parametric $\delta$, a joint formulation that treats $\delta$ as a decision variable, and an alternating primal-dual search in which the first-order oracles move only the right end of the interval bracket and a cut-restricted master moves only the left end, both sharing one cut pool. 
We test on some MIPLIB 2017 hard or open instances and observe superior performance than Gurobi in closing the optimality gap on some of them, whereas Gurobi is faster on every instance it closes within a given time limit. As predicted by one of our guarantees, in our experiments, the lower bound improves almost only through the master, while the first-order oracles supply incumbents and cuts.
}
\setvalue{\MyKeywords}{Feasibility oracle, Frank-Wolfe method, Subgradient method, Nesterov smoothing, Benders decomposition}
\setvalue{\MySubjclass}{}
\setvalue{\MyDate}{\today}

\begin{document}


\ifdefined \preprint
	\author{Juneyoung Yang\thanks{School of Mathematics, University of Edinburgh, UK} \and Akshay Gupte\footnotemark[1]\textsuperscript{\, }\footnote{Maxwell Institute for Mathematical Sciences, UK\\Email: \texttt{agupte@ed.ac.uk}}}
\else\ifdefined \springer
	\titlerunning{\MyRuntitle}
	\author{Juneyoung Yang\inst{1} \and Akshay Gupte\inst{1}}
	\institute{*********}
\fi\fi

\title{\MyTitle}
\date{\MyDate}
\maketitle
\begin{abstract}
{\MyAbstract}
\medskip\\ {\footnotesize\emph{AMS 2020 subject classification.}  \MySubjclass}
\end{abstract}

\section{Introduction}
\label{sec:intro}

A general mixed-integer linear program (MIP) in integer variables $x \in \ZZ^n$ and continuous variables $y \in \RR^m$ has the following form,
\begin{subequations}
\begin{equation}\label{eq:mip}
z^* = \min \left\{p^{\top}x + q^{\top}y \mid  (x,y) \in \setF \right\}
\end{equation}
The feasible set is
\begin{equation}	\label{def:feasible_set}
    \setF \coloneqq \left\{(x,y) \in \setX \times \setY \mid Ax + By \leq b,\; Cx + Dy = d \right\}
\end{equation}
where the variable domains are defined by polyhedra as follows,
\begin{equation}
\setX \coloneqq \left\{ x \in \ZZ^n \cap \mathcal{B}_x \mid Gx \leq g \right\}, \quad \setY \coloneqq \left\{ y \in \RR_+^m \mid Hy \leq h \right\} .
\end{equation}
\end{subequations}
The bounding box on the integer variables is $\mathcal{B}_x \coloneqq \{ x \in \RR^n : \ell_x \leq x \leq u_x \}$ with $\ell_x, u_x \in \ZZ^n$.

MIPs are NP-hard in general, although some specific structures can be solved in polynomial time through specialised exact combinatorial or numerical algorithms. The most widely used generic exact numerical algorithm for MIPs is branch-and-bound with cutting planes, which has witnessed more than six decades of active research and is implemented in state-of-the-art commercial MIP solvers. For large-scale problems, decomposition methods can sometimes converge faster than solving the full MIP with branch-cut. With either approach, the primal (upper) bound on $z^{\ast}$ comes from the objective value of a feasible solution in $\setF$ (incumbent solution), and the dual (lower) bound comes from the optimal value of a tractable convex relaxation of $\setF$. The gap (relative or absolute) between the primal and dual bounds is called the \emph{optimality gap}. Classical and standard ways of reducing this gap are tightening the dual bound through aggressive generation of cutting planes and branching strategies, of which there are many types with different properties~\cite[cf.][]{Conforti2014,bertsimas2005}, in a branch-cut algorithm, and improving the primal bound through heuristics~\cite{berthold2025primal}. Some problems can be solved faster using methods relying on ideas from applied algebra~\cite{de2012algebraic,wassermann2026solving}.

Closing the optimality gap is computationally expensive and time-consuming on large and difficult instances, and in many applications a good incumbent with a tight bound obtained quickly is worth more than optimality certified eventually. This motivates cheap, inexact methods that make fast progress without running branch-and-cut for a long time to completion. We ask whether first-order convex optimization methods~\cite[cf.][]{Beck2017, Nesterov2018}, whose iterations are cheap, can contribute to this goal of shrinking the optimality gap. To the best of our knowledge, ours is the first work taking this approach to reducing the gap. However, we mention that recently, cheap first-order methods, such as the Frank-Wolfe algorithm, have been used for heuristic search in MIPs with a convex objective function~\cite{Hendrych2025,mexi2026frank}.

\subsection{Overview of our Method}

We shift the focus from solving the optimization problem directly to solving a parametric feasibility problem with first-order feasibility oracles. Instead of minimizing the objective explicitly, we take a valid lower bound $\zlb$ on the optimal value and move the objective into the constraint system as one additional row with a parameter $\delta$ as follows : $p^{\top}x + q^{\top}y \leq \zlb + \delta$. Then, we ask for the smallest $\delta \geq 0$ for which the augmented system is feasible. The critical value is $\delta^* = z^* - \zlb$, and an interval $\left[\deltalb, \, \deltaub \right] \ni \delta^*$ is a bound on $z^*$, i.e. $\zlb + \deltalb \leq z^* \leq \zlb + \deltaub$, so that tightening the bracket closes the optimality gap. 
At a fixed $\delta$, the question shifts from optimality to feasibility, and it is a linear program in $y$ for  fixed values of integer variables. Removing $y$ expresses the question through an  indicator $\xi(x,\delta) \in \{0, -\infty\}$ over a cone whose description depends on neither $x$ nor $\delta$. Bounding this cone pivots the feasibility indicator into an infeasibility measure $\gamma(x,\delta)$ that is convex and piecewise linear, quantifying the violation on which first-order methods can descend.

The two ends of the interval are moved by different mechanisms. The right end $\deltaub$ moves when an integer candidate $\hat{x}$ is found and evaluated through one linear program. The left end $\deltalb$ moves only when a certificate holds for every integer point. So the search for $\delta$ needs a different approach for each end of the bracket. The paper follows the order in which we arrived at this conclusion, each step motivating the next.
\begin{romanenum}
    \item An interval search treats $\delta$ as a parameter and calls an oracle at probe values. However, a first-order oracle can certify \textsc{feasible} and almost never \textsc{infeasible}, so probes below $\delta^*$ are often wasted.
    \item A joint formulation treats $\delta$ as a variable and minimizes $c\cdot \gamma(x,\delta) + \delta$ over a product domain. It removes the search, so it is natural to expect it to perform better. However, we show that the minimizer cannot pass a ceiling that the relaxation fixes before any iteration (\Cref{prop:value_of_the_joint_formulation}), and that the direction in $x$ is lost at the minimizer.
    \item An alternating primal-dual search is a hybrid of what works in each: the oracle probes below the incumbent as in (i) and moves only $\deltaub$, and the constrained joint formulation over $\setX$, a cut-restricted master,  only moves $\deltalb$. The two share one pool of cuts.    
\end{romanenum}

\subsection{Contributions} 
First, we provide a framework in which the infeasibility measure $\gamma$, its subgradient and the parametric cuts come from dual solutions over the projection cone, so that the subgradient method, Frank-Wolfe and Benders decomposition differ only in how they use it (\Cref{sec:framework,sec:feasibility_oracles_at_a_fixed_delta}). Second, a statement of what each side can certify: every certificate over a relaxation is capped by a ceiling fixed before the run (\Cref{prop:ceiling}), so the lower bound must come from an integer master over the cuts. Third, a decomposition with first-order oracles as the primal engine and a cut-restricted master for the bound, with empirical evidence on challenging MIPLIB instances, classified as \texttt{hard} or \texttt{open}, where it closes more of the gap than Gurobi alone on instances with a small continuous part (\Cref{sec:computational}). We do not claim that first-order methods certify lower bounds, nor that the framework competes with the solver.

The paper is organized as follows. \Cref{ssec:z_to_delta} reformulates the optimization problem as a parametric feasibility problem and gives an overview of the framework. \Cref{sec:framework} develops the inner level: a projection cone that yields a parametric cut valid at every $\delta$, an infeasibility measure whose dual solution is a subgradient and a cut, and the ceiling that caps the left end of any oracle over a relaxation. \Cref{sec:feasibility_oracles_at_a_fixed_delta} develops two first-order oracles, an alternating projection derived from the subgradient method and Frank-Wolfe with Nesterov smoothing over a cut-restricted integer set, with Benders decomposition as the exact reference. \Cref{sec:obtaining_delta_star} presents the three search strategies, and \Cref{sec:mixed_integer_convex_program_extension} shows how the framework extends to mixed-integer convex programs. \Cref{sec:computational} compares five methods with Gurobi alone on challenging MIPLIB 2017 instances from three seed runs, and \Cref{sec:conclusion} summarizes the findings.

\subsection{Preliminaries}
$\setY$ is a polyhedron and therefore convex, whereas $\setX$ is a finite set of integer points and is nonconvex. 
Let $\setX_R \coloneqq \{ x \in \mathcal{B}_x \colon Gx \leq g\}$ denote the continuous relaxation of $\setX$ by dropping the integrality restriction, so that $\setX = \setX_R \cap \ZZ^n$. Then, $\setX \subseteq \conv(\setX) \subseteq \setX_R \subseteq \mathcal{B}_x$. This set relationship is closely related to what each oracle can certify and is revisited in \Cref{ssec:ceiling_of_relaxation_certificates}. The middle inclusion becomes an equality when the pure integer block is empty. If $r_G = 0$ then $\setX_R = \mathcal{B}_x$, and since $\ell_x, u_x$ are integral, $\conv(\setX) = \conv(\ZZ^n \cap \mathcal{B}_x) = \mathcal{B}_x = \setX_R$. A finite lower bound $\ell_y$ on $y$ is shifted to $0$ by $y' = y - \ell_y \geq 0$. This changes $\zlb$ and $z^*$ by the same constant, $\zlb' = \zlb - q^{\top}\ell_y$ and $z^{*'} = z^* - q^{\top}\ell_y$, leaving $\delta^*$ unchanged.

\begin{assumption} \label{rm:assumptions}
Throughout, we assume the following about \eqref{eq:mip}.
\begin{romanenum}
   \item  $\setF \neq \emptyset$ and $z^*$ is finite,
   \item bounding box $\mathcal{B}_x$ is available and finite, so $\setX$ is a finite set and $\conv(\setX)$, $\setX_R$ are polytopes,
   \item every continuous variable $y_i$ has a finite lower bound,
   \item finite bounds $\zlb \leq z^* \leq \zub$ on the optimum are known; typically,  $\zub$ is the objective value of a point in $\setF$ and $\zlb$ is the optimal value of some convex relaxation of $\setF$.
\end{romanenum}  
\end{assumption}

\section{From Optimization to Parametric Feasibility}\label{ssec:z_to_delta}

The first main step of our work is to reformulate the MIP~\eqref{eq:mip} as a feasibility problem. 
Suppose we have a valid lower bound $\zlb$ and upper bound $\zub$ on $z^*$, both obtained in practice from a branch-and-bound MIP solver terminated early, so that $\zlb \leq z^* \leq \zub$. Since $\zub$ is the incumbent value at termination, it is the objective value of a feasible point. We now reformulate the problem by moving the objective into the constraint system as one additional row with its right-hand side expressed in terms of $\zlb$ and a parameter $\delta$.

\begin{definition}[Parametric Feasible Set]\label{def:parametric_feasible_set}
For $\delta \geq 0$,
\begin{equation}
    \setF(\delta) = \left\{(x,y) \in \setF \mid p^{\top}x + q^{\top}y \leq \zlb+\delta \right\},
    \quad
    \text{with $\setF$ of~\cref{def:feasible_set}}
\end{equation}
\end{definition}

 If $\setF(\delta) \neq \emptyset$, then there exists a feasible $(x^*,y^*) \in \setF(\delta)$ and its objective value is within $\delta$ of $\zlb$. Therefore within $\delta$ of optimality. 

\begin{remark}[Monotonicity]\label{rm:monotonicity}
$\setF(\delta)$ of~\Cref{def:parametric_feasible_set} is monotone non-decreasing in $\delta$. For $\delta_2 \geq \delta_1 \geq 0$, we have $\setF(\delta_1) \subseteq \setF(\delta_2)$. Since, any $(x,y) \in \setF(\delta_1)$ satisfies $p^{\top}x + q^{\top}y \leq \zlb+\delta_1 \leq \zlb+\delta_2$.    
\end{remark}

 We introduce the indicator $\mathds{1}_{\delta}$ so that $\delta^*$ can be expressed as an unconstrained minimization. By monotonicity, the values of $\delta$ with $\setF(\delta) \neq \emptyset$ are described by a single value and this is the value we are searching for:
\begin{equation}\label{eq:critical_threshold}
    \delta^* \coloneqq \inf \left\{\delta \geq 0 \colon \setF(\delta) \neq \emptyset \right\}
    = \inf_{\delta \geq 0} \ \delta +\mathds{1}_{\delta}, \qquad \text{where } \mathds{1}_{\delta} \coloneqq 
    \begin{cases}
        0 \; &\text{if } \setF(\delta) \neq \emptyset\\
        +\infty \; &\text{if } \setF(\delta) = \emptyset
    \end{cases} .
\end{equation}

\begin{lemma}[Critical $\delta$-value]\label{lem:critical_delta_value_lemma}
Let $\delta^*$ be defined by~\eqref{eq:critical_threshold}. Then $\delta^* = z^*-\zlb$, and every $(x,y) \in \setF(\delta^*)$ is optimal for~\eqref{eq:mip}.
\begin{proof}
    $\setF(\delta) \neq \emptyset$ if and only if $\zlb + \delta \geq z^*$, that is $\delta \geq z^* - \zlb$. At $\delta = \delta^* = z^*- \zlb$, the objective row becomes $p^{\top}x + q^{\top}y \leq \zlb+\delta^* = z^*$, so every point of $\setF(\delta^*)$ achieves the optimal value.
\end{proof}
\end{lemma}


\begin{remark}[Why this is not a plain feasibility detection]\label{rm:not_a_plain_feasibility}
Let $\delta_{\max} = \zub-\zlb$. Since $\zub$ is
an obtained incumbent, $\setF(\delta_{\max}) \neq \emptyset$ holds a priori, so detecting feasibility is trivial. The question is how far $\delta$ can be pushed down from $\delta_{\max}$ while $\setF(\delta) \neq \emptyset$, and what can be concluded at each tested value. By \Cref{lem:critical_delta_value_lemma}, a bracket $[\deltalb, \deltaub] \ni \delta^*$ is exactly the bound $\zlb + \deltalb \leq z^* \leq \zlb + \deltaub$, so tightening it to a point is equivalent to solving~\eqref{eq:mip} to optimality.
\end{remark}

 The two ends of the bracket $[\deltalb, \deltaub] \ni \delta^*$ move by different mechanisms and stating this now sets the expectation for the experiments in~\Cref{sec:computational}. The right end moves only when a better candidate is found, so it is on the primal side that a cheap first-order method might do better realistically than waiting for branch-and-bound. The left end requires a certification about every point of $\setX$, which is harder.

\subsection{Overview of the Framework}\label{ssec:overview_of_the_framework}
Before going into the technical development, we summarize the components that appear repeatedly throughout the work, so that the role of each is clear in advance. The framework is structured into two levels and is driven by a search over $\delta \in [0, \delta_{\max}]$. These components are put into a single expression:

\begin{equation}\label{eq:frameork_into_single_expression}
    \delta^* = \underbrace{\min \Big\{ \delta \in [0, \delta_{\max}]}_{\text{search over $\delta$}} :
    \underbrace{\min_{x\ \in \setX}}_{\text{outer-level}}
    \underbrace{\max_{(\lambda,\nu) \in \Lambda} \left[ \alpha(\lambda, \nu)^{\top}x - \beta(\lambda, \nu, \delta)\right]}_{\text{inner-level}} = 0 \Big\}
\end{equation}

 We describe each from the inside out.
\begin{itemize}
    \item \textit{Inner-Level over $y \in \setY$}:
    for a fixed integer candidate and a fixed $\delta$, the problem reduces to the inner maximization which is the dual of an LP feasibility check in $y$. It is an optimization over a single polyhedral cone that depends on neither the candidate nor $\delta$. The dual solution is then used for the infeasibility measure, a descent direction and a cut all at once (\Cref{sec:framework}).
    \item \textit{Outer-Level over $x \in \setX$}:
    given the inner-level output at $\hat{x}_t$, the outer-level produces the next candidate $\hat{x}_{t+1}$. Benders does this by solving an integer master over accumulated cuts, and the subgradient method and Frank-Wolfe method do it by descending on the infeasibility measure $\gamma$ over a convex relaxation of $\setX$ (\Cref{sec:feasibility_oracles_at_a_fixed_delta}).
    \item \textit{Search over $\delta \in [0, \delta_{\max}]$}:
    the outer-level acts as a feasibility oracle at each probe value. Since $\min_{x \in \setX}\gamma(x,\delta)$ is non-increasing in $\delta$ by \Cref{rm:monotonicity}, the feasible $\delta$ form an interval $[\delta^*, \delta_{\max}]$, so the search returns a bracket containing $\delta^*$ (\Cref{sec:obtaining_delta_star}).
\end{itemize}

We clarify the terminology as these names can be easily confused. A feasibility oracle is a procedure that returns one of the three statuses of~\Cref{rm:outer_level_terminations} given $\delta$. All three methods of this study are feasibility oracles. A first-order method is an optimization algorithm that uses (sub)gradients, which includes the subgradient and Frank-Wolfe methods but not Benders. A first-order feasibility oracle is a first-order method applied to $\gamma$ at a fixed $\delta$ together with a procedure that returns a status. Throughout, we shorten this to first-order oracle except where the distinction is needed.

The framework~\eqref{eq:frameork_into_single_expression} uses $\delta$ as the parameter of an outer-level search, which is one of the three strategies we develop. The second keeps the two levels except it moves $\delta$ to a decision variable along with $x$, replacing the search by a single optimization over a product domain. The third alternates between a probe at a fixed $\delta$ and a master in which $\delta$ is a variable. All three are introduced in~\Cref{sec:obtaining_delta_star}. 

\section{Two-Level Framework: The Inner-Level}\label{sec:framework}
This section develops the tools used by every oracle and strategy. The tools include the value function  (\Cref{ssec:continuous_subproblem_and_value_function}), the projection cone and the parametric cuts (\Cref{ssec:projection_cone_and_parametric_cut}), the infeasibility measure $\gamma$ and its dual (\Cref{ssec:infeasibility_measure}), the ceiling on the left end by oracle domains (\Cref{ssec:ceiling_of_relaxation_certificates}), and the ways of obtaining the two ends of the bracket (\Cref{ssec:oracle_outputs}).

\subsection{The Continuous Subproblem and the Value Function}\label{ssec:continuous_subproblem_and_value_function}
Fix an integer candidate $\hat{x} \in \setX$ and $\delta \geq 0$, and check whether there exists $y \in \setY$ such that $(\hat{x},y) \in \setF(\delta)$. This is a pure LP feasibility question with a fixed $\hat{x}$ and every constraint is linear in $y$, and more importantly $\delta$ enters only in the last inequality row. By writing out the ground set explicitly, the constraint system is 
\begin{equation}\label{eq:subproblem_expanded}
\begin{array}{lll}
     \text{(mixed inequality)} &\qquad By \leq b - A\hat{x} &\qquad \text{multiplier} \; \lambda_1 \geq 0\\
     \text{(pure continuous)} &\qquad Hy \leq h &\qquad \text{multiplier} \; \lambda_2 \geq 0\\
     \text{(objective row)} &\qquad q^{\top}y \leq \zlb + \delta - p^{\top}\hat{x} &\qquad \text{multiplier} \; \lambda_3 \geq 0\\
     \text{(mixed equality)} &\qquad Dy = d - C\hat{x} &\qquad \text{multiplier} \; \nu \; \text{free}\\
\end{array}
\end{equation}


\begin{definition}[Continuous Subproblem]\label{def:continuous_subproblem}
For a fixed $\hat{x} \in \setX$ and $\delta \geq 0$,
\begin{subequations}
\begin{equation}\label{eq:continous_subproblem_x}
    SP_y(\hat{x},\delta) : \quad
    \text{find } y \in \RR_+^m \quad \st \quad \bar{B}y \leq \bar{b}(\hat{x},\delta), \quad 
    Dy = d-C\hat{x}
\end{equation}
where,
\begin{equation}\label{eq:B_bar_and_b_bar}
    \bar{B} = 
    \begin{bmatrix}
      B\\
      H\\
      q^{\top}
    \end{bmatrix}
    \in \RR^{r_I \times m}
    , \qquad
    \bar{b}(\hat{x},\delta) = 
    \begin{bmatrix}
      b-A\hat{x}\\
      h\\
      \zlb + \delta - p^{\top}\hat{x}
    \end{bmatrix}
    \in \RR^{r_I}
    , \qquad
    d-C\hat{x} \in \RR^{r_C}
\end{equation}
\end{subequations}
with $r_I = r_A + r_H + 1$ and multipliers $\lambda = (\lambda_1, \lambda_2, \lambda_3) \in \RR_+^{r_I}$ and $\nu \in \RR^{r_C}$.
\end{definition}
 This is a pure feasibility problem in a standard LP form where no objective is minimized and we are interested in any $y$ satisfying the constraints. Note that $\delta$ enters only the last right-hand side. Separating the objective row from the rest of the rows gives the value function.

For $x \in \RR^n$, define the value function that is the best objective value obtainable with a given $x$,
\begin{equation}\label{eq:value_function}
    V(x) \coloneqq p^{\top}x \;+ \; \min_y \left\{q^{\top}y \mid By \leq b -Ax,\; Hy \leq h,\; Dy = d - Cx,\; y \geq 0 \right\}
\end{equation}
 with $V(x) = +\infty$ if the system is infeasible.

\begin{lemma}~\label{prop:sp_via_value_function}
$SP_y(x,\delta)$ is feasible if and only if $V(x) \leq \zlb + \delta$. Therefore, one evaluation of $V(x)$ answers the feasibility question at every $\delta$.
\end{lemma}
\begin{proof}
Observe that $SP_y(x,\delta)$ consists of the rows of~\eqref{eq:value_function} with $p^{\top}x + q^{\top}y \leq \zlb + \delta$. If $V(x) \leq \zlb + \delta$ then an optimal $y$ of~\eqref{eq:value_function} satisfies all constraints of $SP_y(x,\delta)$. Conversely, a feasible $y$ gives $V(x) \leq p^{\top}x + q^{\top}y \leq \zlb + \delta$.
\end{proof}

Every integer candidate produced by any method in this paper is evaluated by this one LP~\eqref{eq:value_function} to answer the feasibility question at every $\delta$. For $x \in \setX$ with $V(x) < \infty$, we call
\begin{equation}\label{eq:threshold}
    \delta_{\text{threshold}}(x) := V(x) - \zlb
\end{equation}
its threshold, the smallest $\delta$ at which $x$ is feasible. 

\subsection{The Projection Cone and Parametric Cut}\label{ssec:projection_cone_and_parametric_cut}
Dualizing $SP_y(\hat{x},\delta)$ with a zero objective gives
\begin{equation}\label{eq:mip_dual}
    (D) \quad \max \; - \bar{b}(\hat{x},\delta)^{\top}\lambda - (d-C\hat{x})^{\top}\nu
    \quad \textrm{s.t.} \quad (\lambda, \nu) \in  \Lambda_0
\end{equation}
whose feasible set is a polyhedral projection cone
\[
\Lambda_0 \coloneqq \left\{ (\lambda, \nu) \in \RR_+^{r_I} \times \RR^{r_C} : B^{\top}\lambda_1 + H^{\top}\lambda_2 + \lambda_3q + D^{\top}\nu \geq 0 \right \} .
\]
Points $(\lambda, \nu) \in \Lambda_0$ combine the rows so that every coefficient of $y$ is non-negative, which eliminates $y$ using only $y \geq 0$. The cone contains neither $\hat{x}$ nor $\delta$, since they appear only in the right-hand sides $\bar{b}$ and $d-C\hat{x}$, meaning there is one cone per instance shared by every candidate, probe and iteration.

\begin{lemma}[Farkas Lemma]\label{lem:farkas}
Let $\hat{x} \in \RR^n$ and $\delta \geq 0$. Exactly one of the following holds:
\begin{romanenum}
    \item (primal feasibility) $\exists \, y \in \RR_+^m \quad \st \quad \bar{B}y \leq \bar{b}(\hat{x},\delta)$ and $Dy =d-C\hat{x}$
    \item (infeasibility certificate) $\exists \, (\lambda, \nu) \in \Lambda_0 \quad \st \quad \bar{b}(\hat{x},\delta)^{\top}\lambda + (d-C\hat{x})^{\top}\nu < 0$    
\end{romanenum}
\end{lemma}

 By applying \Cref{lem:farkas} to $SP_y(\hat{x},\delta)$ of~\Cref{def:continuous_subproblem}, when it is infeasible there exists a Farkas certificate of infeasibility $(\lambda, \nu)$ with $\lambda = (\lambda_1,\lambda_2,\lambda_3) \in \RR_+^{r_A} \times \RR_+^{r_H} \times \RR_+, \; \nu \in \RR^{r_C}$ such that
\begin{align}
    \bar{B}^{\top}\lambda + D^{\top}\nu \geq 0
    &\Longleftrightarrow \; B^{\top}\lambda_1 + H^{\top}\lambda_2 + \lambda_3q + D^{\top}\nu \geq 0
    \label{eq:infeasibility_certificatae_equality}\\
    \bar{b}^{\top}\lambda + (d-C\hat{x})^{\top}\nu < 0
    &\Longleftrightarrow \; \lambda_1^{\top}(b - A\hat{x}) + \lambda_2^{\top}h + \lambda_3(\zlb + \delta - p^{\top}\hat{x}) + \nu^{\top}(d - C\hat{x}) < 0
    \label{eq:infeasibility_certificatae_inequality}
\end{align}

 Observe that~\eqref{eq:infeasibility_certificatae_equality} involves neither $\hat{x}$ nor $\delta$. Both $\hat{x}$ and $\delta$ are only in the objective of the dual~\eqref{eq:mip_dual}, so the feasible region of $(D)$ is the same set at every candidate $\hat{x}$ and every $\delta$ value.

Let $(\lambda, \nu) \in \Lambda_0.$ Any $x$ for which $SP_y(x,\delta)$ is feasible must satisfy
\begin{subequations} 
\begin{align} \label{eq:feasibility_cut_general}
\text{(Parametric cut)} \qquad &\alpha(\lambda, \nu)^{\top} x \leq \beta(\lambda, \nu, \delta) = \tilde{\beta}(\lambda, \nu) + \lambda_3\delta, \\
    \quad
\text{where}  \qquad  &\alpha = A^{\top}\lambda_1 + \lambda_3p + C^{\top}\nu,
    \quad
    \tilde{\beta} = \lambda_1^{\top}b + \lambda_2^{\top}h + \lambda_3\zlb + \nu^{\top}d
\end{align}
\end{subequations}

\begin{lemma}[One cut for every $\delta$]\label{prop:parametric_cut_for_all_delta}
Let $(\lambda, \nu) \in \Lambda_0$. For every $\delta \geq 0$ and every $x \in \RR^n$ for which $SP_y(x,\delta)$ is feasible, the cut~\eqref{eq:feasibility_cut_general} holds. Therefore, a cut generated at one $\delta$ is valid at every other $\delta$, and the cut pool is global over the whole search.
\end{lemma}
\begin{proof}
    For $y$ feasible, $0 \leq y^{\top}(\bar{B}^{\top}\lambda + D^{\top}\nu) \leq \bar{b}(x,\delta)^{\top}\lambda + (d-Cx)^{\top}\nu$. Rearranging as in~\eqref{eq:feasibility_cut_general} results in a single term $\lambda_3\delta$, and neither $\Lambda_0$ nor the rearrangement depends on $x$ or $\delta$.
\end{proof}

 Two features of~\eqref{eq:feasibility_cut_general} are used throughout the remainder of this work. First, only $\lambda_1$, $\lambda_3$ and $\nu$, the blocks whose rows involve $x$, appear in $\alpha$, and $\alpha$ is also the subgradient used by the first-order methods in \Cref{sec:feasibility_oracles_at_a_fixed_delta}, so the cut and the direction are the same vector. Second, $\delta$ appears only through $\lambda_3\delta$ on the right-hand side, which is non-decreasing in $\delta$ since $\lambda_3 \geq 0$. The value function LP produces one of two kinds of cut, exactly as in Benders decomposition except that the optimality cut carries $\delta$ explicitly.

\begin{lemma}[Feasibility and optimality cuts]\label{prop:feasibility_and_optimality_cut}
Let $\hat{x} \in \RR^n$.
\begin{romanenum}
    \item If $V(\hat{x}) = +\infty$, a Farkas ray with $\lambda_3 = 0$ gives a feasibility cut $\alpha^{\top} x \leq \tilde{\beta}$ that does not contain $\delta$ and is violated at $\hat{x}$
    \item If $V(\hat{x}) < \infty$, the optimal dual of the LP defining $V(\hat{x})$ is a point of $\Lambda_0$ with $\lambda_3 = 1$, and its optimality cut $\alpha^{\top} x \leq \tilde{\beta} + \delta$ is exact at $\hat{x}$.
\end{romanenum}
\end{lemma}
\begin{proof}
    (i) is~\Cref{lem:farkas} for the LP of $V$. (ii) The dual of LP of $V(\hat{x})$ is $\max \{-\lambda_1^{\top}(b - Ax) - \lambda_2^{\top}h - \nu^{\top}(d - Cx) : B^{\top}\lambda_1 + H^{\top}\lambda_2 + D^{\top}\nu \geq -q, \; \lambda_1,\lambda_2 \geq 0\}$ whose feasible set is $\Lambda_0$ at $\lambda_3 = 1$. Since $V(\hat{x})$ is finite, strong duality gives $V(\hat{x}) = \alpha^{\top} \hat{x} - \tilde{\beta} + \zlb$.
\end{proof}

\subsection{Pivot to the Infeasibility Measure}\label{ssec:infeasibility_measure}
For $x \in \RR^n$ and $\delta \geq 0$, the feasibility of $SP_y(x,\delta)$ can be written as an indicator
\begin{equation}\label{eq:feasibility_test}
    \xi(x,\delta) := \min_{(\lambda,\nu) \in \Lambda_0} \left[\tilde{\beta}(\lambda,\nu) + \lambda_3\delta - \alpha(\lambda,\nu)^{\top}x\right] \in  \{0, -\infty\}
\end{equation}
with $\xi(x,\delta) = 0$ if and only if $SP_y(x,\delta)$ is feasible and $\xi(x,\delta) = -\infty$ otherwise. For $\xi^*(\delta) = \max_x \xi(x,\delta)$, we have $\setF(\delta) \neq \emptyset$ if and only if $\xi^*(\delta) = 0$. However, the indicator gives no direction and maximizing it over $\setX$ is not usable by any first-order method. Therefore, we bound the cone and replace the indicator with a magnitude.

\begin{definition}[Infeasibility Measure]
For $x \in \RR^n$ and $\delta \geq 0$,
\begin{equation}\label{eq:infeasibility_measure}
    \gamma(x, \delta) \coloneqq \min_{y \in \RR_+^m, t \geq 0} \quad t
    \quad \textrm{s.t.} \quad 
    \bar{B}y \leq \bar{b}(x,\delta) + t e_I, \;
    -t e_E \leq Dy - (d-Cx) \leq t e_E
\end{equation}
where $e_I = (1,\ldots,1)^{\top} \in \RR^{r_I}$, $e_E = (1,\ldots,1)^{\top} \in \RR^{r_C}$ are vectors of all ones and $\bar{B}$, $\bar{b}$ are as in~\eqref{eq:B_bar_and_b_bar}. The slack variable $t$ in~\eqref{eq:infeasibility_measure} is the smallest uniform amount that the rows would have to be relaxed to make the system feasible at $x$. It quantifies how far $x$ is from feasibility at the current $\delta$. Although the candidates tested for feasibility are integer, $\gamma$ is defined for all $x \in \RR^n$ because the first-order methods evaluate it at fractional iterates.
\end{definition}

 The primal~\eqref{eq:infeasibility_measure} is feasible and bounded below, so LP duality gives
\begin{equation}\label{eq:gamma_strong_dual}
    \gamma(x, \delta) 
    = \max_{(\lambda,\nu) \in \Lambda} \left[\alpha(\lambda,\nu)^{\top}x - \beta(\lambda, \nu, \delta) \right]
    \quad
    \Lambda := \left\{(\lambda, \nu) \in \Lambda_0 : e^{\top}\lambda + \|\nu\|_1 \leq 1\right\}
\end{equation}
since $t \geq 0$, its coefficient must be non-negative, meaning $e^{\top}\lambda + \|\nu\|_1 \leq 1$ and $y \geq 0$ gives $\Lambda_0$. The feasibility indicator~\eqref{eq:feasibility_test} and the infeasibility measure~\eqref{eq:infeasibility_measure} optimize the same function over the same cone. The only difference is that $\xi$ minimizes over all of $\Lambda_0$ while $\gamma$ maximizes over bounded $\Lambda$, so that
\begin{equation}\label{eq:xi_and_delta}
\xi(x,\delta) = 
\begin{cases}
    0 &\text{if } \gamma(x,\delta) = 0\\
    -\infty &\text{if } \gamma(x,\delta) > 0
\end{cases}
\end{equation}
Bounding the cone converts an indicator into a magnitude, and this is what makes descent possible in \Cref{sec:feasibility_oracles_at_a_fixed_delta}.

\begin{lemma}
\label{prop:structure_of_gamma}
$\gamma$ has the following structure:
\begin{romanenum}
    \item It is non-negative, convex, piecewise linear and non-smooth in $(x,\delta)$ and non-increasing in $\delta$. It is the maximum of the parametric cuts of the finitely many vertices of $\Lambda$
    \item For $x \in \setX$, $\gamma(x, \delta) = 0$ if and only if there exists $y \in \setY$ with $(x,y) \in \setF(\delta)$
    \item If ($\lambda^*, \nu^*)$ is a dual solution of the maximum in~\eqref{eq:gamma_strong_dual}, then $\alpha(\lambda^*, \nu^*) \in \partial_x \gamma(x,\delta)$ and $-\lambda_3^* \in \partial_{\delta} \gamma(x,\delta)$. Wherever $\gamma$ is differentiable in $\delta$, $\partial\gamma/\partial\delta = -\lambda_3^*$.
\end{romanenum}
\end{lemma}
\begin{proof}
     (i) Each term in~\eqref{eq:gamma_strong_dual} is affine in $(x,\delta)$ and a pointwise maximum of convex functions is always convex, so $\gamma$ is convex. Because $\Lambda$ is a polytope, the maximum is at one of its finitely many vertices. Therefore, $\gamma$ is a maximum of finitely many affine functions, making it piecewise linear and non-differentiable at the breakpoints.
     (ii) By~\eqref{eq:gamma_strong_dual}, $\gamma(x,\delta) = 0$ if and only if no $(\lambda,\nu) \in \Lambda$ achieves a positive value of $\alpha^{\top}x - \beta$. Since $\Lambda$ is obtained from $\Lambda_0$, a violating point exists in $\Lambda$ if and only if it is in $\Lambda_0$. By~\Cref{lem:farkas}, this is exactly feasibility of $SP_y(x,\delta)$, i.e. $(x,y) \in \setF(\delta)$ for some $y \in \setY$.
     (iii) is the subgradient inequality.
\end{proof}

 \Cref{prop:structure_of_gamma}(i) links the methods of this paper. The cuts come from the same cone, and the methods differ only in how they use them. Benders accumulates cuts by finding one violated cut per iteration and re-solves a master over all of them, whereas first-order methods evaluate the most violated cut and uses it as a direction.

\begin{remark}[The role of $\lambda_3$]\label{rm:lambda3}
    The multiplier $\lambda_3$ is the single most important scalar of the framework.
    (i) Derivative: $\partial\gamma/\partial\delta = -\lambda_3$ by~\Cref{prop:structure_of_gamma}
    (ii) Cut: A parametric cut is $\alpha^{\top}x \leq \tilde{\beta} + \lambda_3\delta$. When $\lambda_3 = 0$, the cut does not contain $\delta$ (cf.~\cref{eq:feasibility_cut_general})
    (iii) Probe: The Newton step $\delta + \gamma/\lambda_3$ is undefined at $\lambda_3 = 0$, and in this case the search falls back to bisection (\Cref{def:delta_newton_step})
    (iv) Direction: The objective row is involved in the descent direction only through the term $\lambda_3p$, so when $\lambda_3$ is small, the Frank-Wolfe method is independent of the objective (\Cref{rm:failure_of_fw}).
Note that $\lambda_3 \leq 1$ since the dual feasible set \eqref{eq:gamma_strong_dual} is defined with $e^{\top}\lambda + \|\nu\|_1 \leq 1$ with $\lambda \geq 0$, and in practice $\lambda_3 \ll 1$. To summarize, when the objective row is not the row driving infeasibility, the framework is independent of $\delta$ and becomes $\delta$-independent feasibility.
\end{remark}

\subsection{The Ceiling of Relaxation Certificates}\label{ssec:ceiling_of_relaxation_certificates}
A first-order method cannot work on the nonconvex $\setX$. The subgradient method works on $\setX_R$ and the Frank-Wolfe method requires only a linear minimization oracle, and therefore works on $\conv(\setX)$. What each can certify is decided by its domain.

For $\delta \geq 0$, denote
\begin{equation} \label{def:relaxation_values}
    \Gamma(\delta) \coloneqq \min_{x \in \setX}\; \gamma(x, \delta),
    \qquad
    \Gamma_{\conv}(\delta) \coloneqq \min_{x \in \conv(\setX)}\; \gamma(x, \delta),
    \qquad
    \Gamma_R(\delta) \coloneqq \min_{x \in \setX_R}\; \gamma(x, \delta)
\end{equation}
and let $z_{\text{LP}}$ and $z_{\text{conv}}$ be the optimal values of~\eqref{eq:mip} with $x \in \setX$ replaced by $x \in \setX_R$ and $x \in \conv(\setX)$.

\begin{lemma}[Ceiling]\label{prop:ceiling}
The three functions are non-negative, non-increasing, and piecewise linear on $[0, \delta_{\max}]$. In addition, $\Gamma_{\conv}$ and $\Gamma_R$ are both convex and $\Gamma_R(\delta) \leq \Gamma_{\conv}(\delta) \leq \Gamma(\delta)$. Moreover, $z_{\text{LP}} \leq z_{\text{conv}} \leq z^*$ and
\begin{equation}\label{eq:ceiling}
    \Gamma_R(\delta) = 0 \Longleftrightarrow \delta \geq z_{\text{LP}} - \zlb,
    \quad
    \Gamma_{\conv}(\delta) = 0 \Longleftrightarrow \delta \geq z_{\text{conv}} - \zlb,
    \quad
    \Gamma(\delta) = 0 \Longleftrightarrow \delta \geq \delta^*
\end{equation}
Consequently, a certificate over a relaxation moves the left end at most to the ceiling $\max\{0, z_{\text{LP}} - \zlb\}$ over $\setX_R$ or $\max\{0, z_{\text{conv}} - \zlb\}$ over $\conv(\setX)$.
\end{lemma}

\begin{proof}
\eqref{eq:ceiling} is from $\setX \subseteq \conv(\setX) \subseteq \setX_R$. As in~\Cref{prop:structure_of_gamma}(ii), $\Gamma_R(\delta) = 0$ if and only if some $x \in \setX_R$ has a $y \in \setY$ satisfying the mixed rows with $p^{\top}x + q^{\top}y \leq \zlb + \delta$ that is if and only if $z_{\text{LP}} \leq \zlb + \delta$. The same applies with $\conv(\setX)$.
\end{proof}

 \Cref{prop:ceiling} shows that the left end of every first-order oracle over a relaxation has a limit that is fixed before any iteration begins, which we call the ceiling. It does not depend on the algorithm or on how long it runs.

\begin{remark}[The ceiling depends on the seed run]\label{rm:ceiling_depends_on_the_seed_run}
    In our setting $\zlb$ is the bound of a branch-and-bound run, which includes the presolve, the cutting planes and the branching of the solver. So in many cases $\zlb \geq z_{\text{conv}} \geq z_{\text{LP}}$, and no relaxation certificate moves the left end at all. The ceiling is positive only when $\zlb$ is weaker than the relaxation, for example when the solver is stopped early at its root. This is the reason why the experiments start from three different seed runs (\Cref{ssec:experiment_setting}).
\end{remark}

\subsection{Oracle Outputs and the Two Ends of the Bracket}\label{ssec:oracle_outputs}

\begin{remark}[Oracle Outputs] \label{rm:outer_level_terminations}
Each outer-level method terminates with exactly one of the following three statuses at a given $\delta$: (i) \textsc{feasible}: a point $(\hat{x},y^*) \in \setF(\delta)$ is returned, certifying $\setF(\delta) \neq \emptyset$, providing an upper bound on $\delta^*$, (ii) \textsc{infeasible}: $\setF(\delta) = \emptyset$ is returned, providing a lower bound on $\delta^*$,
(iii) \textsc{unknown}: an iteration or time limit was reached, providing no information about $\delta^*$
\end{remark}

\begin{remark}
Any oracle can return \textsc{feasible}. However, status \textsc{infeasible} requires a statement about every point in $\setX$, and Benders decomposition produces one at every $\delta < \delta^*$. A first-order oracle over a relaxation produces one only below its ceiling (\Cref{prop:ceiling}). Its only way to break the ceiling is an integer program, such as the linear minimization oracle of Frank-Wolfe over a cut-restricted set, which certifies \textsc{infeasible} when the set is empty. This structural limitation is why the first-order oracles are complemented with the parametric-cuts of~\ref{sssec:lower_bound_from_parametric_cuts}.
\end{remark}

 The \textsc{feasible} and \textsc{infeasible} statuses of~\Cref{rm:outer_level_terminations} move the right and left ends, respectively. The right end can be pushed past the probe value using the candidate itself and one additional LP, whereas the left end needs the dual side.

\subsubsection{Tightening the right end from a feasible candidate}\label{sssec:upper_bound_from_a_feasible_candidate}


\begin{lemma}[Right end]\label{prop:right_end}
For every $\hat{x} \in \setX$ with $V(\hat{x}) < \infty$, $\delta^* \leq \delta_{\text{threshold}}(\hat{x})$ of~\eqref{eq:threshold}. If $SP_y({\hat{x},\delta})$ is feasible then $\delta^* \leq \delta_{\text{threshold}}(\hat{x}) \leq \delta$. 
\end{lemma}
\begin{proof}
    By~\Cref{prop:sp_via_value_function}, feasibility at $\delta$ means $V(\hat{x}) \leq \zlb + \delta$, so $\delta_{\text{threshold}}(\hat{x}) = V(\hat{x}) - \zlb \leq \delta$. Since $(\hat{x},y)$ is feasible, $z^* \leq V(\hat{x})$ and therefore $\delta^* = z^* - \zlb \leq V(\hat{x}) - \zlb = \delta_{\text{threshold}}(\hat{x})$. 
\end{proof}

 Therefore, one could update $\deltaub \gets \delta$ when a feasibility oracle returns \textsc{feasible}, but one LP on the returned $\hat{x}$ gives the stronger update $\deltaub \gets \min\{\deltaub, \delta_{\text{threshold}}(\hat{x})\}$ and it applies to every evaluated integer point. This is where most of the primal progress in~\Cref{sec:computational} comes from.

\subsubsection{Certifying the left end from accumulated cuts}\label{sssec:lower_bound_from_parametric_cuts}
Certifying the left end is fundamentally harder than the right end, since the certificate has to hold for all points in $\setX$. The parametric cuts provide it.

\begin{definition}[Cut-restricted set and $\delta$-dependent Master Problem]\label{def:cut_restricted_set_and_master_problem_min_delta}
Let $\delta_{\max} = \zub-\zlb$. Given a finite set $\setC$ of parametric cuts $(\alpha_k, \tilde{\beta}_k, \lambda_{3,k})$,
\begin{equation}
\begin{aligned}
    \mathcal{S}_\setC &:= \left\{(x,\delta) \in \setX \times [0, \delta_{\max}] : \alpha_k^{\top} x \leq \tilde{\beta}_{k} + \lambda_{3,k}\delta, \; k \in \setC\right\}\\
    \method{MP'}(\setC) &: \quad \deltalb(\setC) := \min\{\delta : (x,\delta) \in \mathcal{S}_\setC\}
\end{aligned}
\end{equation}
\end{definition}

\begin{corollary}[Left end from cuts]\label{prop:left_end_from_cuts}
For a set $\setC$ of finitely many parametric cuts, $(x^*, \delta^*) \in \mathcal{S}_\setC$ for optimal $x^*$, so $\deltalb(\setC) \leq \delta^*$ and $\setF(\delta) = \emptyset$ for all $\delta < \deltalb(\setC)$.
\end{corollary}
\begin{proof}
    It follows from~\Cref{prop:parametric_cut_for_all_delta} at $(x^*, \delta^*)$.
\end{proof}

 Together with~\Cref{prop:right_end}, we obtain $\deltalb(\setC) \leq \delta^* \leq \delta_{\text{threshold}}(\hat{x})$ for every set of cuts and tested candidate. Observe that the first inequality is determined only by the cuts that involve $\delta$, so only cuts with $\lambda_3 > 0$ can move it (\Cref{rm:lambda3}). If $\lambda_{3,k} = 0$ for all $k$, then no constraint of \method{MP'} involves $\delta$, the seed incumbent $\hat{x}_0$ satisfies every cut, and $\deltalb(\setC) = 0$. Therefore, a run may generate many cuts and say nothing about $\delta^*$. With $\lambda_3 = 0$ throughout, the cuts exclude points only. This explains a large part of our initial experiments (\Cref{ssec:initial_strategies}). In contrast to the ceiling of~\Cref{prop:ceiling}, \method{MP'} has no limit below $\delta^*$, because the cuts are applied to the integer points of $\setX$ instead of a convex relaxation of it. The price is that \method{MP'} is an integer program. Two cuts with $\lambda_3 = 1$ are available before any oracle runs from one LP, and both are in $\setC$ from the start. The first cut uses the objective and the pure continuous rows.

\begin{definition}[Tightened Ground Set]\label{def:tightened_setX}
For $\delta \geq 0$,
\begin{equation}\label{eq:tightened_setX}
\setX(\delta) := \setX \cap \left\{x : p^{\top}x \leq \zlb + \delta - q_{\text{min}}\right\},
\qquad 
q_{\text{min}} := \min\{q^{\top}y : y \in \setY\}
\end{equation}
where $q_{\text{min}}$ is the value of an LP over $\setY$, solved once per instance.
\end{definition}

\begin{lemma}\label{prop:tightened_setX_valid}
For $\delta \geq 0$, every $x \in \setX$ for which $SP_y(x,\delta)$ is feasible satisfies $x \in \setX(\delta)$, and $\setX(\delta) = \emptyset$ certifies $\setF(\delta) = \emptyset$. 
\end{lemma}
\begin{proof}
    Let $x \in \setX$ be such that $SP_y(x,\delta)$ is feasible. With the corresponding $y \in \setY$ we have $p^{\top}x + q^{\top}y \leq \zlb + \delta$ and $q^{\top}y \geq q_{\text{min}}$, so $p^{\top}x \leq \zlb + \delta - q^{\top}y \leq \zlb + \delta - q_{\text{min}}$.
\end{proof}

 We call the row in~\eqref{eq:tightened_setX} the objective cutoff row. It removes points that cannot be feasible at $\delta$ whatever the mixed rows are, and it is strong when the cost is dominated by the integer part. The second uses the mixed rows as well. It is the optimality cut of~\Cref{prop:feasibility_and_optimality_cut}(ii) at the solution $x_{\text{LP}}$ of the LP relaxation instead of at an integer point.

\begin{lemma}[Seed cut]
    Let $z_{\text{LP}}$ be the value of the LP relaxation of~\eqref{eq:mip}, and $(u_1,u_2,\nu)$ be its optimal dual multipliers of the mixed inequality, pure continuous and mixed equality rows. Then $((u_1,u_2,1),\nu) \in \Lambda_0$ and its cut $\alpha^{\top}x \leq \tilde{\beta} + \delta$ gives
    \begin{equation}
        \deltalb(\text{seed cut}) = \max \Big\{0, \min_{x \in \setX} \left[\alpha^{\top}x -\tilde{\beta}\right]\Big\} \geq \max\{0, z_{\text{LP}} - \zlb\}
    \end{equation}
\end{lemma}
\begin{proof}
    Dual feasibility of the LP relaxation in $y \geq 0$ is $q + B^{\top}u_1 + H^{\top}u_2 + D^{\top}\nu  \geq 0$, which is in $\Lambda_0$ at $\lambda_3 = 1$. Minimizing the Lagrangian of the LP relaxation over $y \geq 0$ gives $\alpha^{\top}x -\tilde{\beta} + \zlb$ and the inequality follows from $\setX \subseteq \setX_R$.
\end{proof}

 The seed cut costs the LP relaxation only, and its minimum over $\setX$ is one integer program. No internal cut of the solver is needed. Its role is to start the master, because without it, the first bounds of \method{MP'} are far below zero and many cuts are spent only to reach the level of the LP relaxation, which we observed in the initial study (\Cref{ssec:initial_strategies}). \Cref{tab:domains_and_left_end_certification} summarizes what each method can certify on the left end with respect to different domains.
\begin{table}[H]
    \centering
    \small
    \begin{tabular}{lcll}
        \toprule
        \textbf{Method} & \textbf{Domain} & \textbf{Integer Candidates} & \textbf{Best Possible $\deltalb$} \\
        \midrule
        Benders / \method{MP'} & $\setX$ & master solution & $\delta^*$\\
        Subgradient (Alternating Projection) & $\setX_R$ & rounding (projection onto $\setX$) & $\max\{0, z_{\text{LP}}-\zlb\}$\\
        Frank-Wolfe & $\conv(\setX)$ & LMO vertices & $\max\{0, z_{\text{conv}}-\zlb\}$\\
        Frank-Wolfe over $\mathcal{S}_\setC$& $\mathcal{S}_\setC$ & LMO vertices & up to $\delta^*$\\
        \bottomrule
    \end{tabular}
    \caption{Domains and the left end certification by each method}
    \label{tab:domains_and_left_end_certification}
\end{table}

\section{Feasibility Oracles at a Fixed $\delta$}\label{sec:feasibility_oracles_at_a_fixed_delta}
We now turn to the outer-level. A feasibility oracle takes a $\delta$ value and returns one of the three statuses of~\Cref{rm:outer_level_terminations}. Every integer candidate is evaluated by $V$ (\cref{eq:value_function} and \Cref{prop:sp_via_value_function}), which gives one cut, a feasibility or an optimality cut (\Cref{prop:feasibility_and_optimality_cut}). The oracles differ in how each produces integer candidates and what each can certify. Benders decomposition is the exact reference, and the two first-order oracles, the subgradient method and the Frank-Wolfe method, both descend on the infeasibility measure $\gamma(x,\delta)$ introduced in \Cref{ssec:infeasibility_measure}. Their key difference is in how they remain inside the domain throughout the iterations: the subgradient method relies on a projection, whereas the Frank-Wolfe method uses a linear minimization oracle. 

\subsection{Benders Decomposition: the Exact Reference}\label{ssec:benders_decomposition}
At a fixed $\delta$, Benders decomposition~\cite{Benders1962} solves the master $MP(\delta)$: find $x \in \setX$ satisfying all accumulated cuts at $\delta$, tests the solution by $V$ and adds its cut. Each cut excludes the point $\hat{x}_{k}$ that generated it (\Cref{prop:feasibility_and_optimality_cut}), so the method terminates after at most $|\setX|$ iterations with \textsc{feasible} or with \textsc{infeasible} certifying $\setF(\delta) = \emptyset$. It is the only oracle that certifies \textsc{infeasible} at every $\delta < \delta^*$. Replacing the zero objective by $\min \delta$ gives \method{MP'} (\Cref{def:cut_restricted_set_and_master_problem_min_delta}), which removes the search with its value being a valid left end at every iteration and reaches $\delta^*$ finitely (\Cref{prop:left_end_from_cuts}). In our initial study, where Benders decomposition was included as a baseline, \method{MP'} returned $\delta^*$ exactly on \texttt{mas74} in 13 and \texttt{mas76} in 12 master solves (33s and 12s), whereas bisection with $MP(\delta)$ needed 64 and 83 master solves for a bracket of width 19.4 and 3.5. The opposite behavior showed on \texttt{neos5} $(n = 53)$, where \method{MP'} did not finish in 900s while bisection returned a valid bracket. \method{MP'} is harder to solve than $MP(\delta)$, since it must locate $\delta^*$, removing the freedom of finding any feasible point, whereas $MP(\delta)$ checks feasibility. Exactness does not necessarily imply fast computation and the trade-off is clear. The cost is decided by the difficulty of the master, not by the size of the instance. Therefore, the paper uses the master only for the left end, and the integer points are produced by cheaper methods.

\subsection{Subgradient Method to Alternating Projection}\label{ssec:subgradient_method_to_alternating_projection}
The subgradient method descends on $\gamma(x,\delta)$ over $\setX_R$ with the subgradient $g_t = \alpha(\lambda_t^*, \nu_t^*)$ (\Cref{prop:structure_of_gamma}) obtained at no additional cost from the LP already solved, and the Polyak step $\eta_t = \gamma(x_t,\delta)/\|g_t\|^2$ since the target value 0 is known for every $\delta \geq \delta^*$. The projection onto $\setX_R$ is componentwise $\Pi_{\mathcal{B}_x}(x)_i = \min\{\max\{x_i, l_{x,i}\}, u_{x,i}\}$ when $r_G = 0$ and a quadratic program otherwise. Each iterate $x_t$ is continuous and the projection keeps it continuous. Integer candidates $\hat{x}_t = \text{round}(x_t)$ are tested by $V$, but never re-enter the iteration. At each iteration, we record $\gamma_{\text{cont}} = \gamma(x_t,\delta)$ and $\gamma_{\text{int}} = \gamma(\hat{x}_t,\delta)$ separately, and only $\gamma_{\text{int}}$ can return \textsc{feasible} and may be used to update the bracket.

The weakness of the method does not come from the descent but from the integer points. In a typical run, $\gamma_{\text{cont}}$ decreases while $\gamma_{\text{int}}$ does not move. In our initial study on \texttt{neos-4338804-snowy}, the iterate moved by 0.0048 in Euclidean norm over 1859 iterations, so its rounding never changed and the probe tested a single candidate. This shows the need for a better recovery step to translate the progress made in the relaxation into feasible integer points.

\begin{definition}[Zero Infeasibility Set]\label{def:zero_infeasibility_set}
For $\delta \geq 0$
\begin{equation}
    \setS(\delta) = \{x \in \setX_R : \gamma(x,\delta) = 0\} = \{x \in \setX_R \mid \exists y \in \RR_+^m : \bar{B}y \leq \bar{b}(x,\delta), Dy = d - Cx\}
\end{equation}
For every $\delta \geq 0$, the set $\setS(\delta)$ is a polyhedron and an integer point $x \in \setX$ is feasible at $\delta$ if and only if $x \in \setS(\delta)$.
\end{definition}

 The recovery needs a second projection onto the integer set $\setX$ and a way back to $\setS(\delta)$, which we obtain by alternating two projections. Starting from the point $x_t$ reached by the continuous descent, the recovery is
\begin{equation}\label{eq:subgradient_recovery}
\begin{aligned}
    \hat{x}_t &= \Pi_{\setX}(x_t) \in \arg\min_{x \in \setX} \|x-x_t\|_1 &\quad \text{(IP)}\\
    \qquad
    x_{t+1} &= \Pi_{\setS(\delta)}(\hat{x}_t) \in \arg\min_{x \in \setS(\delta)} \|x-\hat{x}_t\|_1 &\quad \text{(LP)}
\end{aligned}
\end{equation}

 This is an alternating projection between a polyhedron and an integer set, which is a form of the feasibility pump of \citet{FischettiGloverLodi2005}, with the objective row included so that the projection aims at $\delta$. Alternating projection converges only when both sets are closed and convex, which $\setX$ is not, so the iteration may cycle as the feasibility pump does, cycling prevention rule is needed in practice. In the initial study, this recovery produced over 8000 distinct integer points per probe where the plain subgradient method produced one. Therefore we keep the two projections and call the oracle \method{Pump}.

The recovery moves the difficulty rather than removing it, since it places an integer program inside the loop, which is exactly the cost the framework was intended to avoid. The alternative is to operate on $\conv(\setX)$ directly, where a linear minimization already returns integer points. 

\subsection{Frank-Wolfe with Nesterov Smoothing}\label{ssec:fw_with_nesterov_smoothing}

The Frank-Wolfe (\method{FW}) Method~\cite{FrankWolfe1956}, also known as the conditional gradient method, minimizes a smooth convex function $f$ over a convex compact set $\mathcal{P}$,
\begin{equation}\label{eq:frank_wolfe}
    v_t = \arg\min_{v\in \mathcal{P}}\langle \nabla f(x_t), v\rangle \quad \text{(LMO)},
    \qquad
    x_{t+1} \gets (1-\eta_t)x_t + \eta_tv_t
\end{equation}
It descends on $\gamma$ like the subgradient method, but it is projection-free and uses a linear minimization oracle (LMO) instead. It has become very popular recently; see \cite{Pokutta2024, CGFW2022, jaggi2013revisiting}. 

Two properties make \method{FW} appealing in our setting. First, the LMO replaces a projection that is expensive whenever the domain is not a box, which is the case when $r_{G} >0$. Second, and more importantly, the minimum of a linear function over $\mathcal{P} = \conv(\setX)$ is at a vertex and every vertex of $\conv(\setX)$ belongs to $\setX$, so the LMO is an integer program and its output $v_t$ an integer point. This avoids the rounding step of the subgradient method, which causes the gap between $\gamma_{\text{cont}}$ and $\gamma_{\text{int}}$. We write $v_t$ rather than $x_t$ to distinguish the vertex from the iterate, which is fractional in general. The price is that $\conv(\setX)$ is reached only through integer programs, meaning every Frank-Wolfe step costs one IP over $\setX$, and the method is first-order only in how it chooses the direction.

\begin{lemma}[Primal gap and Frank-Wolfe gap, \cite{CGFW2022}]
\label{prop:primal_and_frank_wolfe_gap}
Let $f$ be a convex and differential over a compact convex set $\mathcal{P}$. For all $x_t \in \mathcal{P}$ with LMO vertex $v_t$, the Frank-Wolfe gap $g_t^{\text{FW}} = \langle \nabla f(x_t), x_t-v_t \rangle$ is non-negative and bounds the primal gap, $0 \leq f(x_t) - f(x^*) \leq g_t^{\text{FW}}$.
\end{lemma}

 The Frank-Wolfe gap comes at no additional cost and is computable without the knowledge of a minimizer, unlike the primal gap. However, $\gamma$ is non-smooth by \Cref{prop:structure_of_gamma} and its gradient does not exist everywhere, meaning \method{FW} cannot be applied to $\gamma$ directly. Hence, we need to smooth the $\gamma$ function before using \method{FW}.
 
We consider two basic smoothing techniques. The Moreau envelope~\cite[cf.][]{ParikhBoyd2014} smooths in the primal space, whereas \citet{Nesterov2005} smoothing acts in the dual space. We employ the latter by adding a strongly convex penalty $\mu d(\lambda,\nu)$ to the dual~\eqref{eq:gamma_strong_dual} to obtain a smooth surrogate. Let 
\[
d(\lambda,\nu) \coloneqq \frac{1}{2}\|(\lambda,\nu) -(\lambda_0,\nu_0)\|^2 
\] 
be a prox-function with prox-center $(\lambda_0, \nu_0) \in \Lambda$. For a smoothing parameter $\mu > 0$, our surrogate is 
\begin{equation}\label{eq:gamma_mu}
    \gamma_\mu(x, \delta) 
    = \max_{(\lambda,\nu) \in \Lambda} \left[ \alpha(\lambda,\nu)^{\top}x - \beta(\lambda, \nu,\delta) - \mu d(\lambda,\nu)\right]
\end{equation}

\begin{lemma}[\cite{Nesterov2005}] \label{prop:nesterov_properties}
Nesterov Smoothing has the following properties : 
\begin{romanenum}
    \item The maximizer $(\lambda_\mu^*,\nu_\mu^*)(x,\delta)$ is unique and $\gamma_\mu$ is differentiable with $\nabla_x\gamma_\mu(x,\delta) = \alpha(\lambda_\mu^*,\nu_\mu^*)$
    \item $\nabla_x\gamma_\mu$ is Lipschitz with constant $L_\mu = M^2/\mu$, where $M = \max_{(\lambda,\nu) \in \Lambda} \|\alpha(\lambda,\nu)\|$
    \item $\gamma_\mu(x,\delta) \leq \gamma(x,\delta) \leq \gamma_\mu(x,\delta) + \mu D_\Lambda$ with $D_\Lambda = \max_{(\lambda,\nu) \in \Lambda} d(\lambda, \nu)$    
\end{romanenum}
\end{lemma}

\begin{remark}[Choice of the smoothing parameter $\mu$]
\Cref{prop:nesterov_properties} presents a trade-off. By (iii) the surrogate underestimates $\gamma$ by at most $\mu D_\Lambda$, making a small $\mu$ appealing for accuracy. However, by (ii) a small $\mu$ makes the gradient of the surrogate steep. A textbook choice such as $\mu = 10^{-3}$ cannot be used here, since the magnitude of $\gamma$ is small and instance-dependent. For example, on one of our instances, the objective row had $\lambda_3 \approx 6.6 \times 10^{-6}$ and $\gamma$ in $10^{-4}$, so $\mu = 10^{-3}$ would create a bias larger than the function being smoothed. Therefore, we set
\begin{equation}
    \mu = \frac{\rho\gamma(x_0,\delta)}{D_\Lambda},
    \quad \rho \in (0,1)
\end{equation}
so that the bias is a fixed fraction $\rho$ of the function it is smoothing. We use $\rho = 0.01$ throughout and do not tune it as $\mu$ does not affect the validity of any bound.
\end{remark}

Applying \Cref{prop:primal_and_frank_wolfe_gap} to $f = \gamma_{\mu}$ over $\mathcal{P}$ and using $\gamma_{\mu} \leq \gamma$ from~\Cref{prop:nesterov_properties}(iii) gives
\begin{equation}\label{eq:fw_lower_bound_using_gap}
    \gamma_\mu(x_t,\delta)-g_t^{\text{FW}} \leq \min_{x \in \mathcal{P}} \gamma_\mu(x,\delta) \leq \min_{x \in \mathcal{P}} \gamma(x,\delta)
\end{equation}
The left-hand side is a lower bound that is computable using the Frank-Wolfe gap. When $\gamma_\mu(x_t,\delta)-g_t^{\text{FW}} > 0$, there is no point of $\mathcal{P}$ that has $\gamma = 0$ and if $\mathcal{P}$ contains every integer point that is feasible at $\delta$ then $\setF(\delta) = \emptyset$. This is one way for the Frank-Wolfe method to move the left end without solving an additional IP. When $\mathcal{P} = \conv{\setX}$, the right-hand side is $\Gamma_{\text{conv}}(\delta)$ so this certificate has a ceiling by~\Cref{prop:ceiling}.

\begin{remark}[Causes of the classical Frank-Wolfe failure]\label{rm:failure_of_fw}
In mixed-integer optimization, the LMO is computationally expensive to call at every iteration, and the usefulness of Frank-Wolfe depends entirely on the number of distinct vertices the LMO returns. Two mechanisms cause this: (i) the gradient changes very little between iterations, so the LMO returns the exact same integer vertex repeatedly or zig-zags among a few; (ii) $\lambda_3$ is small and contributes almost nothing to the direction $g_t$, so the vertices are nearly independent of the objective. Both are failures of the direction, and~\Cref{ssec:cut_restricted_lmo} repairs them through the domain of the LMO.
\end{remark}

\subsection{The Cut-Restricted Linear Minimization Oracle}\label{ssec:cut_restricted_lmo}
The integer candidates generated by Frank-Wolfe are obtained through its linear minimization oracle, and the quality of the search depends on the candidates the LMO returns. Specifically, the candidates are obtained by minimizing $\langle g_t, v\rangle$ over $\setX$, where the objective enters the gradient $g_t$ only through the term $\lambda_3p$. When $\lambda_3$ is very small, the candidates are nearly independent of the objective. Additionally, the oracle may repeatedly return the same vertex, particularly when $g_t$ remains almost unchanged across iterations. These repeated candidates are redundant and more importantly, uninformative for the search. Therefore, we repair this by strengthening the LMO domain in two ways.

The first is to introduce one objective-related row, replacing $\setX$ by the tightened ground set $\setX(\delta)$ (\Cref{def:tightened_setX}). By~\Cref{prop:tightened_setX_valid}, it removes only points that cannot be $\delta$-feasible, so the oracle is still valid while its candidates are forced to satisfy the objective row even when $\lambda_3$ is small. It preserves the first-order character of the method, since each iteration still requires only one linear minimization over a fixed set and the extra row costs one LP per instance. In the initial study, this oracle produced candidates with respect to the objective, but the vertices still repeated and the iterates stalled.

The second is to restrict the LMO further by the accumulated cuts of all integer points tested so far, $v_t \gets \arg \min \{\langle \nabla_x \gamma_\mu(x_t, \delta), v\rangle : (v,\delta) \in \setS_\setC\}$, where $\setC$ contains the initial cuts of~\Cref{sssec:lower_bound_from_parametric_cuts} and the cuts of all tested vertices. Then the LMO is no longer over a fixed set. It is the Benders master $MP(\delta)$ of~\Cref{ssec:benders_decomposition} with the gradient as its objective. In other words, the first-order method now decides which point of the master is tested, and the cuts decide which points are left to test. With these two repairs, Frank-Wolfe becomes a gradient-guided generator of new candidates at $\delta$, repairing~\Cref{rm:failure_of_fw}. 

\Cref{algo:FW_nesterov} is the oracle where by \Cref{prop:nesterov_properties}(i) the smoothed gradient LMO step is
\begin{equation}
    v_t = \arg \min_{v \in \setX} \langle \nabla \gamma_\mu(x_t,\delta), v\rangle = \arg \min_{v \in \setX} \left(A^{\top}\lambda_{\mu,1}^* + \lambda_{\mu,3}^*p + C^{\top}\nu_{\mu}^*\right)^{\top}v
\end{equation}

\begin{algorithm}[t]
\caption{Frank-Wolfe with Nesterov Smoothing for MIP Feasibility (\method{FW})
}
\textbf{Input:} $\zlb$, $\delta \leq \deltaub$, incumbent $\hat{x}$, cut pool $\setC$, time $T$\\
\textbf{Output:} \textsc{feasible} with a new incumbent, or \textsc{infeasible}, or \textsc{unknown}
\begin{algorithmic}[1]
\State Initialize: $x_0 \gets \hat{x}$
\While{$t \leq T$}
    \Statex \textbf{[Inner Level]}
        \State Obtain the smoothed dual: $(\lambda_\mu^*,\nu_\mu^*)(x_t,\delta)$
        and $g_t \gets A^{\top}\lambda_{\mu,1}^* + \lambda_{\mu,3}^*p + C^{\top}\nu_{\mu}^*$
    \Statex \textbf{[Outer Level]}
        \State LMO: $v_t \gets \arg \min \{\langle g_t, v\rangle : (v,\delta) \in \setS_\setC\}$
        \State \textbf{if} the LMO domain is empty \textbf{then} \Return \textsc{infeasible} 
        \State $g_t^{\text{FW}} \gets \langle g_t, x_t-v_t \rangle$ \Comment{Frank-Wolfe gap}
        \State \textbf{if} $\gamma_\mu(x_t,\delta) - g_t^{\text{FW}} > 0$ \textbf{then} \Return \textsc{infeasible}
        \State Solve the value function $V(v_t)$ LP, update $\deltaub$ and add its cut to $\setC$
        \State \textbf{if} $\deltaub$ decreased \textbf{then} \Return \textsc{feasible} with $v_t$
    \Statex \textbf{[Outer Level Update]}
        \State $x_{t+1} \gets (1-\eta_t)x_t + \eta_tv_t$ with $\eta_t \gets 2/(t+2)$
\EndWhile
\State \Return \textsc{unknown}
\end{algorithmic} \label{algo:FW_nesterov}
\end{algorithm}

\section{Strategies for Obtaining $\delta^*$}\label{sec:obtaining_delta_star}
The oracles in \Cref{sec:feasibility_oracles_at_a_fixed_delta} answer a question at a fixed $\delta$ and the remaining question is how $\delta$ value is chosen. All three strategies tackle the same problem. By~\Cref{lem:farkas} and~\Cref{prop:structure_of_gamma},
\begin{equation}\label{eq:joint}
    \delta^* = \min\{\delta : \gamma(x,\delta) = 0, \; x \in \setX, \; \delta \in [0, \delta_{\max}]\}
\end{equation}
which is the framework~\eqref{eq:frameork_into_single_expression} with $\delta$ written as a variable. The strategies differ in how they treat the parts as the integer search fixes $\delta$ and keeps $x \in \setX$, the joint formulation makes $\delta$ as a variable and relaxes $x \in \setX$, and the alternating search does each of the two.
We present the strategies in the order we developed them, as the weakness of each motivates the next.

\subsection{Interval Search: $\delta$ as a Parameter}\label{ssec:interval_search_over_delta}
Since $\setF(\delta)$ is monotone by \Cref{rm:monotonicity}, locating $\delta^*$ is root-finding problem with the goal to find a bracket $[\deltalb,\deltaub] \ni \delta^*$ by calling a feasibility oracle at probe values. The interval search starts from $[\deltalb, \deltaub] = [0, \delta_{\max}]$, calls an oracle at a probe value inside the bracket and updates
\begin{equation}
    \text{\textsc{feasible} at $\delta$ with $\hat{x}$ : $\; \deltaub \gets \min\{\deltaub, \delta_{\text{threshold}}(\hat{x})\}$},
    \qquad
    \text{\textsc{infeasible} at $\delta$ : $\; \deltalb \gets \max\{\deltalb, \delta\}$}   
\end{equation}
and \textsc{unknown} does not move either end. The process repeats on the narrowed interval until its width is below the tolerance. Bisection does not use anything the oracle learned at the previous probe, but the dual solution provides both the value $\gamma$ and the slope $-\partial\gamma/\partial\delta$ (\Cref{prop:structure_of_gamma}(iii)), so a Newton step is available for free as a by-product.

\begin{definition}[$\delta$-Newton Step]\label{def:delta_newton_step}
Let $x \in \setX$ and $\delta \geq 0$ with $\gamma(x,\delta) > 0$ and $\lambda_3^* = -\partial\gamma/\partial\delta(x,\delta) > 0$. Then $\delta$-Newton step at $(x,\delta)$ is the root of the tangent to $\gamma$ at $\delta$,
$\delta_{\text{Newton}}(x,\delta) := \delta + \gamma(x,\delta)/\lambda_3^*$.
\end{definition}

\begin{lemma}\label{prop:newton_step}
Under the assumptions of~\Cref{def:delta_newton_step} and $V(x) < \infty$, $\delta < \delta_{\text{Newton}}(x,\delta) \leq \delta_{\text{threshold}}(x)$.
\end{lemma}
\begin{proof}
    The first inequality follows from $\gamma(x,\delta) > 0$ and $\lambda_3^* > 0$. The second inequality comes from the tangent of the convex function $\gamma$ at $\delta$ lies below it, so the $\delta$-Newton step cannot go beyond $\delta_{\text{threshold}}(x)$.
\end{proof}

 The step is undefined when $\lambda_3^*(x,\delta) = 0$, when the objective row is not the one driving infeasibility at $x$ (\Cref{rm:lambda3}), so it is guarded by bisection. In our experiments $\lambda_3 = 0$ was common and the Newton step did not change the bracket, so the rule for the next probe must adjust to \textsc{unknown}. We use the adjusted probe value
\begin{equation}\label{eq:adjusted_probe_value}
    \delta_k = \deltalb + \theta_k(\deltaub-\deltalb)
\end{equation}
with $\theta_0 = \frac{1}{2}$, which is bisection. If the probe returns \textsc{unknown} then the adjusted probe was too ambitious and $\theta_{k+1} = \min\{\frac{1}{2}(1+\theta_k), \theta_{\max}\}$ moves the next probe towards $\deltaub$. When $\deltaub$ improves, $\theta$ is back to $\theta_0$ and $\theta_{\max} < 1$ keeps the probe to stay below $\deltaub$.

Starting from the incumbent $\hat{x}_0$, each probe fixes $\delta_k$ below the right end. At that probe, the incumbent is infeasible and it is the objective row that is violated so the direction contains $\lambda_3p$ with $\lambda_3 > 0$. Every probe restarts with a direction which is why the interval search finds good candidates. However, its weakness is on the other side where a first-order oracle returns \textsc{infeasible} only below its ceiling so most probes below $\delta^*$ end with \textsc{unknown} and spend whole time without moving either end. Note that their cuts remain valid at every $\delta$ (\Cref{prop:parametric_cut_for_all_delta}) and \method{MP'} over them gives a left end that does not depend on any probe outcomes. This is where \Cref{ssec:alternating_primal_dual_search} begins.

\subsection{Joint Formulation: $\delta$ as a Variable}\label{ssec:joint_minimization}
The interval search treats every probe independently in the sense that the probe values are proposed rather than optimized, and a probe that returns \textsc{unknown} discards the iterates that produced it. An alternative is to use the convex and piecewise linear infeasibility measure jointly in $(x,\delta)$ (\Cref{prop:structure_of_gamma}(i)), and minimize in $(x,\delta)$ at once rather than in $x$ at each fixed $\delta$. Throughout this section, let $\bar{\setX} \in \{\setX_R, \conv(\setX)\}$ denote the convex relaxation the oracle works on, so that the joint domain $\bar{\setX} \times [0, \delta_{\max}]$ is convex and compact by~\Cref{rm:assumptions}(ii). Let $z_{\bar{\setX}} \in \{z_{\text{LP}}, z_{\text{conv}}\}$ and $\Gamma_{\bar{\setX}} \in \{\Gamma_{\text{R}}, \Gamma_{\text{conv}}\}$ be the corresponding value and function of~\Cref{def:relaxation_values}.

\begin{definition}[Joint Feasibility Problem]\label{def:joint_feasibility_problem}
The joint feasibility problem and its penalized form with a weight $c > 0$ are
\begin{equation}\label{eq:joint_feasibility_problem}
    \min_{x,\delta} \delta \quad \st \quad \gamma(x,\delta) \leq 0, \quad (x,\delta) \in \bar{\setX} \times [0, \delta_{\max}],
    \qquad
    J_{\bar{\setX}}(c) := \min_{(x,\delta) \in \bar{\setX} \times [0, \delta_{\max}]} c\gamma(x,\delta) + \delta
\end{equation}
\end{definition}

 The constrained form is convex, since the objective is linear and $\gamma$ is convex in $(x,\delta)$, and $\gamma \leq 0$ is the same as $\gamma = 0$. However, neither first-order oracle can be used directly, so the constraint is moved into the objective with a penalty. The subgradient of the penalized objective comes from the same LP at a fixed $\delta$, with one extra term:
\begin{equation}
\begin{pmatrix}
    c\alpha(\lambda^*,\nu^*)\\
    1-c\lambda_3^*
\end{pmatrix}
\in
\partial[c\gamma(x,\delta) + \delta]
\end{equation}

 The weight $c>0$ is needed for the following reason. Every $(\lambda,\nu) \in \Lambda$~\eqref{eq:gamma_strong_dual} satisfies $e^{\top}\lambda + \|\nu\|_1 \leq 1$ with $\lambda \geq 0$ so $\lambda_3^* \leq 1$ and $1-\lambda_3^* \geq 0$. With $c=1$ the derivative $1-\lambda_3^*$ in $\delta$ is non-negative everywhere, and the penalized objective is minimized at $\delta = 0$ and does not find $\delta^*$. With a weight $c>0$, the derivative $1 - c\lambda_3^*$ is negative where $c\lambda_3^* > 1$ or $c > 1/\lambda_3^*$. This is a convex and piecewise linear minimization over a convex set that can be solved by using the first-order methods without interval search. Since the domain is a product, the projections onto $\bar{\setX}$ and $[0, \delta_{\max}]$ are separate, with the ceiling $\delta_{\bar{\setX}}^* = \max\{0, z_{\bar{\setX}}-\zlb\}$ of~\Cref{prop:ceiling}. 

\begin{lemma}[Value of the joint formulation]\label{prop:value_of_the_joint_formulation}
The constrained problem in~\eqref{eq:joint_feasibility_problem} obtains the value $\delta^*_{\bar{\setX}}$, and for $c > 0$
\begin{romanenum}
    \item $J_{\bar{\setX}}(c) \leq \delta^*_{\bar{\setX}} \leq \delta^*$, so the penalized value is a valid left end which does not pass the ceiling.
    \item Every minimizer $(x,\delta)$ of the penalized problem has $\delta \leq \delta^*_{\bar{\setX}}$
\end{romanenum}
\end{lemma}
\begin{proof}
    The first comes from~\eqref{eq:ceiling}. For $x \in \setX$ that has $\gamma(x,\delta^*_{\bar{\setX}}) = 0$ and $(x,\delta^*_{\bar{\setX}})$ has the value $\delta^*_{\bar{\setX}}$, which gives (i). Since $\gamma \geq 0$, every point with $\delta > \delta^*_{\bar{\setX}}$ has a penalized value larger than $\delta^*_{\bar{\setX}} \geq J_{\bar{\setX}}(c)$, which gives (ii).
\end{proof}

 \Cref{tab:outcome_cases_of_the_joint_formulation} shows what a minimizer certifies. The case $\gamma > 0$ and $\delta = \delta_{\max}$ cannot occur since the seed incumbent is feasible, meaning $\gamma = 0$ at $\delta_{\max}$.

\begin{table}[H]
    \centering
    \small
    \begin{tabular}{cccl}
         \toprule
         $\gamma(x,\delta)$ & $\delta$ & $x$ & certification \\
         \midrule
         = 0 & $> 0$ & integer & $\delta^* = \delta$ \\
         = 0 & $> 0$ & continuous & $\deltalb = \delta$, no upper bound \\
         = 0 & $= 0$ & any & cannot move $\deltalb$\\
         $> 0$ & $\in (0, \delta_{\max})$ & any & $\deltalb = J_{\bar{\setX}}(c)$ \\
         \bottomrule
    \end{tabular}
    \caption{Possible outcomes of the joint formulation at a minimizer $(x,\delta)$}
    \label{tab:outcome_cases_of_the_joint_formulation}
\end{table}

 The joint formulation was expected to do better than the interval search on the primal side as well, since no probe is wasted, but it does not. At an iterate with $\gamma(x_t,\delta_t) = 0$ no cut is violated, the maximum in~\eqref{eq:gamma_strong_dual} is obtained at $(\lambda, \nu) = 0$, and the subgradient is $(0,1)$, which lowers $\delta$ and ignores $x$. Therefore, the iteration has three phases. It starts at $(\hat{x}_0,\delta_{\max})$ where $\gamma = 0$ and only lowers $\delta$. When $\gamma$ becomes positive, the direction in $x$ exists but it leads to the nearest relaxed-feasible point which is fractional and $\gamma$ returns to zero. Then the iterate settles at a minimizer of~\Cref{prop:value_of_the_joint_formulation}(ii) at the ceiling or below. When the ceiling is zero then $\delta \approx 0$ where no candidate is feasible. The interval search does not have this issue only because it never lets $\gamma$ to reach zero at the start of a probe.

The ceiling is fixed because the domain is fixed, and it needs the cuts to be applied to break it. Keeping $x \in \setX$ in the constrained form and replacing $\gamma(x,\delta) \leq 0$ by the cuts collected gives exactly $\method{MP'}(\setC)$ of~\Cref{def:cut_restricted_set_and_master_problem_min_delta}, since $\gamma(x,\delta) \leq 0$ holds if and only if every parametric cut holds (\Cref{prop:structure_of_gamma}(i)). Over a fixed convex relaxation the best certificate is the ceiling (\Cref{prop:ceiling}) and to break such ceiling, an integer program \method{MP'} that asks for the left end directly is needed. Therefore, from the joint formulation, we take \method{MP'} as the mechanism of the left end, and we do not use the joint iteration to find candidates.

\subsection{Alternating Primal-Dual Search}\label{ssec:alternating_primal_dual_search}
The two previous strategies work in complementary ways. The alternating primal-dual search gives each end of the bracket separate mechanism: the probe of the interval search for the right end and the master of the joint formulation for the left end. The name comes from each round alternating one primal probe and one dual master solve, in contrast to the joint formulation which moves $x$ and $\delta$ together.

\begin{itemize}
    \item \textit{Primal side (moves $\deltaub$ only)}: an oracle of~\Cref{sec:feasibility_oracles_at_a_fixed_delta} runs at $\delta_k$ of~\eqref{eq:adjusted_probe_value} from the incumbent, so its direction works as in the interval search. Every integer candidate is tested by $V$ (\Cref{prop:right_end})
    \item \textit{Dual side (moves $\deltalb$ only)}: after every probe, $\method{MP'}(\setC)$ is solved for a given time and its bound is a certified left end (\Cref{prop:left_end_from_cuts}). $\deltalb$ is moved only by the certificate.
    \item All cuts are in one pool $\setC$, which is valid at every $\delta$ (\Cref{prop:parametric_cut_for_all_delta}). The cuts of the oracle's candidates enter the master, which would have to find them by branching if otherwise, and the solutions of the master are tested by $V$ and their cuts enter the LMO of Frank-Wolfe.
\end{itemize}

\begin{algorithm}[H]
\caption{Alternating Primal-Dual Search}
\textbf{Input:} $\zlb$, $\zub$, seed incumbent $\hat{x}_0$, $\text{oracle} \in \{\method{FW}, \method{Pump}\}$, time $T$\\
\textbf{Output:} bracket $[\deltalb, \deltaub] \ni \delta^*$ and the best candidate found
\begin{algorithmic}[1]
\State Solve the LP relaxation and $q_{\text{min}}$, $\setC$, set $\deltalb$
\State $\deltaub \gets \delta_{\max}$, test $\hat{x}_0$ by $V$ and add its cut to $\setC$
\While{$\deltaub-\deltalb \geq \epsilon$ and $\text{time } \leq T$}
    \Statex \textbf{[Primal Side]}
        \State $\delta_k \gets \deltalb + \theta(\deltaub-\deltalb)$
        \State Run the oracle at $\delta_k$, test every candidate by $V$ \Comment{$\deltaub$, cuts}
        \State \textbf{if} \textsc{infeasible} \textbf{then} $\deltalb \gets \max\{\deltalb, \delta_k\}$ \Comment{certificate}
        \State \textbf{if} \textsc{unknown} \textbf{then} $\theta \gets \min\{\frac{1}{2}(1+\theta), \theta_{\max}\}$
    \Statex \textbf{[Dual Side]}
        \State Continue $\method{MP'}(\setC)$, test its solutions by $V$ \Comment{$\deltaub$, cuts}
        \State $\deltalb \gets \max\{\deltalb, \min\{\text{bound of the tree}, \deltaub\}\}$ 
        \State \textbf{if} $\deltaub$ decreased \textbf{then} $\theta \gets \theta_0$
\EndWhile
\State \Return bracket $[\deltalb, \deltaub] \ni \delta^*$ and the best candidate
\end{algorithmic} \label{algo:alternating_primal_dual_search}
\end{algorithm}

 The alternating search is not a new way of solving the joint problem by a first-order method. On the dual side it is Benders decomposition, and the first-order oracles do not certify anything beyond their ceiling except through an integer program. What is new relative to Benders decomposition is the primal side and the exchange. The integer candidates come from a first-order oracle at a probe value and arrive with their cuts, so the master does not have to generate them. What is new relative to the interval search is that no probe is wasted, since an \textsc{unknown} probe still leaves cuts that the master uses. The exchange is clear and whether it is worth is an empirical question, which~\Cref{sssec:alternating_search_contribution} answers.

\begin{remark}[Handing the incumbent back to the solver]\label{rm:handing_back_to_the_solver}
The right end is a feasible solution and can be given to the solver as a MIP start to test whether an improved incumbent helps branch-and-bound. This is a separate comparison and is not part of the experiments included here.
\end{remark}

\section{Extension to Mixed-Integer Convex Programs} \label{sec:mixed_integer_convex_program_extension}

 The framework is developed in the MILP setting, which is also the setting of the experiments in~\Cref{sec:computational}. This section shows that the framework extends to mixed-integer convex programs. We start from the general formulation and bring it to a form that matches~\eqref{eq:mip}. We replace the linear objective by a convex objective and the linear rows by convex rows:
\begin{equation}\label{eq:micp}
    z^* = \min_{x,y} \quad  f(x,y)
    \quad \st \quad
    g(x,y) \leq 0, \;
    Cx + Dy = d, \;
    x \in \setX, \; y \in \setY
\end{equation}
where $f$ and each component of $g = (g_1, \cdots, g_N)$ are convex jointly in $(x,y)$. Since a nonlinear equality makes the feasible set nonconvex, the equality rows stays linear. 

In the linear setting, the objective was moved into the constraint system as the single row $p^{\top}x + q^{\top}y \leq \zlb + \delta$. In the convex setting, we introduce a continuous variable $\omega$, minimize $\omega$, and add the row $f(x,y) - \omega \leq 0$ to $g$ with the bounds $\zlb \leq \omega \leq \zub$. Additionally, we keep the affine components of $g$ separate as $Ax + By \leq b$ and keep the nonlinear ones in $g$. It is important to note that nonlinear rows that involve only $x$ or only $y$ stay in $g$, so that the constraints defining the sets $\setX$ and $\setY$ remain linear. As a result, we obtain the form of~\eqref{eq:mip} with one additional block of convex rows:
\begin{equation}\label{eq:micp_main}
    z^* = \min_{x,y} \quad p^{\top}x + q^{\top}y
    \quad \st \quad
    Ax + By \leq b, \;
    Cx + Dy = d, \;
    g(x,y) \leq 0, \;
    x \in \setX, \; y \in \setY
\end{equation}
 The objective row $p^{\top}x + q^{\top}y \leq \zlb + \delta$ is still linear and the results from \Cref{sec:mifp} remain the same: the parametric feasible set, monotonicity, the critical value $\delta^* = z^* - \zlb$ and the bracket are independent of the form of the constraints. In addition to \Cref{rm:assumptions}, we assume: (i) each $g_i$ is convex and differentiable, (ii) $\setY$ is bounded so that every minimum is available, (iii) (Slater) for every $\hat{x} \in \setX$ with $V(\hat{x}) < \infty$, there exists $y \in \setY$ satisfying the linear rows with $g(\hat{x},y) < 0$.

With~\eqref{eq:micp_main}, at a fixed candidate $\hat{x}$ and $\delta$, the inner system is~\eqref{eq:subproblem_expanded} with one additional block of mixed mixed convex rows $g(\hat{x},y) \leq 0$ with multiplier $\lambda_4 \geq 0$, which is a convex feasibility problem in $y$. The value function $V$ is~\eqref{eq:value_function} with this block, and the infeasibility measure~\eqref{eq:infeasibility_measure} includes the convex rows relaxed by the same slack $g(x,y) \leq te_N$, where $e_N$ is the vector of ones. With $\lambda = (\lambda_1, \lambda_2, \lambda_3, \lambda_4) \geq 0$, the Lagrangian dual function of the inner problem becomes
\[
    \min_y \left[\lambda_1^{\top}(A\hat{x}+By-b) + \lambda_2^{\top}(Hy-h) + \lambda_3^{\top}(p^{\top}\hat{x}+q^{\top}y-\zlb-\delta) + \lambda_4^{\top}g(\hat{x},y) + \nu^{\top}(C\hat{x}+Dy-d) \right] .
\]
 This is no longer linear in $\hat{x}$ since $\hat{x}$ enters in $g(\hat{x},y)$. However, as in the linear case, $\delta$ enters only through the term $\lambda_3\delta$, so the role of $\lambda_3$ is unchanged. 

\begin{lemma}
Under the additional assumptions,
\begin{romanenum}
    \item $V$ is convex, $\gamma$ is convex in $(x,\delta)$ and non-increasing in $\delta$, and for $x \in \setX$, $\gamma(x,\delta) = 0$ if and only if $V(x) \leq \zlb + \delta$
    \item \Cref{prop:ceiling,prop:right_end,prop:left_end_from_cuts,prop:value_of_the_joint_formulation} hold as stated.
    \item For $\hat{x} \in \setX$ with $V(\hat{x}) < \infty$, let $\hat{y}$ be optimal with multipliers $(\lambda_1, \lambda_2, \lambda_4, \nu)$. Then the optimality cut 
    \begin{equation}\label{eq:micp_cut}
        \tilde{\alpha}^{\top}x \leq \left[ \tilde{\alpha}^{\top}\hat{x} - V(\hat{x}) + \zlb \right] + \delta,
        \qquad
        \tilde{\alpha} = p + A^{\top}\lambda_1 + C^{\top}\nu + \nabla_xg(\hat{x},\hat{y})^{\top}\lambda_4 \in \partial V(\hat{x})
    \end{equation}
    is valid for every $x$ feasible at $\delta$.
\end{romanenum}
\end{lemma}
\begin{proof}
    (i) $V$ and $\gamma$ are minima over $y$ of functions that are jointly convex, so they are convex and is equivalent to~\Cref{prop:sp_via_value_function} whose proof does not use linearity.
    (ii) the proofs use (i).
    (iii) Let $L(x,y)$ be the Lagrangian of $V$ with these multipliers. It is convex in $(x,y)$, $\nabla_xL(\hat{x},\hat{y}) = \tilde{\alpha}$, $L(\hat{x},\hat{y}) = V(\hat{x})$ by complementary slackness. For $(x,y)$ feasible, $p^{\top}x + q^{\top}y \geq L(x,y) \geq V(\hat{x}) + \tilde{\alpha}^{\top}(x-\hat{x})$ so minimizing over $y$ gives $V(x) \geq V(\hat{x}) + \tilde{\alpha}^{\top}(x-\hat{x})$ and $V(x) \leq \zlb + \delta$ gives~\eqref{eq:micp_cut}.
\end{proof}

 The cut~\eqref{eq:micp_cut} has the linear case form $\alpha^{\top}x \leq \tilde{\beta} + \delta$ so the cut pool, \method{MP'} and the alternating search carry over to the convex setting. What does not carry over is the single cone since its multipliers depend on $x$ through $g$, so $\gamma$ is no longer a maximum of finitely many affine functions. 

\section{Computational Experiments}\label{sec:computational}
The experiments ask the following questions. Do our algorithms  obtain information that a standard solver does not on either end of the bracket of hard or open instances? Does the left end move, aligning with the theory of~\Cref{sec:framework} ? How does each strategy perform, and can the instances that benefit be identified before the run? We first summarize an initial study of the interval search and the joint formulation (\Cref{ssec:initial_strategies}), which motivated the alternating search, and then present the results of the three strategies under one setting (\Cref{ssec:computational_results}).

All computational experiments are conducted with an Apple MacBook M4 Pro (2024) with 16GB of RAM. We use Gurobi version 13.0.0 with an academic license, and  its Python interface\footnote{Python Gurobi: \url{https://pypi.org/project/gurobipy}} \texttt{gurobipy} using Python 3.13.5. 

\subsection{Instances}
Our test instances are from MIPLIB 2017~\cite{MIPLIB2017}. 
The framework developed in \Cref{sec:framework} requires instances satisfying the conditions of~\Cref{rm:assumptions}, so we keep instances with both integer and continuous variables, at least one mixed row ($r_A + r_C > 0$), a finite integer $x$ domain (needed by the master, the projection and the LMO), and a finite, non-negative lower bound on continuous variables so that the shift in $y$ domain gives $\setY \in \RR_+^m$. Of the 1066 instances of the collection set, 511 meet these conditions. For the experiments we further require a best known solution in \texttt{miplib2017-v36.solu} so that $\delta^*$ is known or bounded by the best known value for \texttt{open} instances, and $r_G > 0$ since otherwise $\conv(\setX) = \setX_R$ and the two first-order domains coincide. The latter is not a requirement of the framework, which is in fact cheapest when $r_G = 0$. Each filtered instance is classified as \texttt{easy}, \texttt{hard} or \texttt{open} by looking up its name in the three most up-to-date status files: \texttt{easy-v18.test}, \texttt{hard-v30.test} and \texttt{open-v29.test}.

Since our interest is in instances that the solver does not close, the set consists of 21 instances classified as \texttt{hard} or \texttt{open}, which we call \textit{challenging} from here on, and three \texttt{easy} instances are kept for observation. \Cref{tab:instances} lists the selected 24 instances.

\begin{table}[H]
\centering
\small
\begin{tabular}{llrrrrr}
\toprule
\textbf{Instance} & \textbf{Status} & $n$ & $m$ & $r_G$ & \textbf{Root (s)} & \textbf{Gurobi 300\,s} \\
\midrule
\texttt{fhnw-binschedule2} & open & 30{,}972 & 1 & 6{,}994 & 12.3 & 6.38\% \\
\texttt{bppc6-06} & open & 3{,}920 & 2 & 40 & 3.6 & 8.64\% \\
\texttt{bppc6-02} & hard & 4{,}782 & 2 & 40 & 4.0 & 6.03\% \\
\texttt{mkc} & hard & 5{,}323 & 2 & 3{,}409 & 0.3 & 0.10\% \\
\texttt{rvb-sub} & hard & 33{,}763 & 2 & 446 & 5.1 & 78.0\% \\
\texttt{gmut-76-40} & open & 24{,}332 & 6 & 2{,}570 & 4.2 & 0.01\% \\
\texttt{gmut-76-50} & open & 68{,}859 & 6 & 2{,}570 & 7.5 & 0.04\% \\
\texttt{gmut-75-50} & hard & 68{,}859 & 6 & 2{,}549 & 6.7 & 0.02\% \\
\texttt{core4284-1064} & open & 21{,}705 & 9 & 4{,}286 & 26.0 & 1.49\% \\
\texttt{core2586-950} & open & 13{,}215 & 11 & 2{,}588 & 12.6 & 1.68\% \\
\texttt{neos-4555749-wards} & open & 89{,}130 & 17 & 101{,}559 & 20.5 & 19.1\% \\
\texttt{probportfolio} & hard & 300 & 20 & 1 & 3.8 & 37.0\% \\
\texttt{assign1-10-4} & open & 520 & 52 & 124 & 2.6 & 12.3\% \\
\texttt{neos-5261882-treska} & hard & 2{,}730 & 170 & 408 & 34.2 & 25.3\% \\
\texttt{usAbbrv-8-25\_70} & hard & 1{,}681 & 631 & 668 & 0.4 & 9.92\% \\
\texttt{siena1} & open & 11{,}775 & 1{,}966 & 311 & 21.2 & 56.8\% \\
\texttt{lr1dr02vc05v8a-t360} & open & 18{,}645 & 2{,}165 & 11{,}880 & 16.7 & 59.6\% \\
\texttt{set3-16} & open & 1{,}424 & 2{,}595 & 576 & 0.7 & 51.6\% \\
\texttt{gasprod1-1} & open & 4{,}053 & 6{,}867 & 12{,}640 & 1.1 & 13.1\% \\
\texttt{van} & hard & 192 & 12{,}289 & 131 & 120.0 & 23.2\% \\
\texttt{neos-1423785} & open & 1{,}920 & 19{,}586 & 1{,}920 & 1.2 & 8.59\% \\
\midrule
\texttt{mas74} & easy & 150 & 1 & 1 & 0.2 & closed \\
\texttt{gmu-35-50} & easy & 1{,}914 & 5 & 422 & 0.1 & 0.01\% \\
\texttt{neos5} & easy & 53 & 10 & 3 & 0.0 & closed \\
\bottomrule
\end{tabular}
\caption{Test set of 24 instances: 21 challenging (\texttt{hard} or \texttt{open}) and 3 \texttt{easy}, sorted by the number of continuous variables $m$. Last column is relative gap of Gurobi after 300 seconds.}
\label{tab:instances}
\end{table}

\subsection{Experiment Setting and Termination}\label{ssec:experiment_setting}
Every result in this section depends on when the run was stopped, therefore the budget, tolerance and stopping rules are organized here rather than scattered throughout experiments.

\paragraph{Resources} Gurobi runs on the \texttt{.mps} files using one thread and \texttt{MIPGap} = 0. Every method has the same total run time of $T = 300$ seconds from the start of the seed run. Gurobi alone, the reference, runs for $T$ from scratch. Our methods start from a seed run, a plain Gurobi run terminated early in one of three modes, and run within the remaining window. The seed run output is stored and reused for every method on the same instance since Gurobi under a wall-clock limit is not reproducible.

\paragraph{Seed Run} By~\Cref{rm:ceiling_depends_on_the_seed_run}, the ceiling depends on $\zlb$, so each instance is run from three seed modes. In the \textit{root-LP} mode, Gurobi is stopped after the root LP of its presolved model (node limit 0), so $\zlb \approx z_{\text{LP}}$ and the incumbent is weak. In the \textit{root} mode (node limit 1), it is stopped after the root node, which includes the cuts and heuristics of the solver at the root. In the \textit{time} mode, Gurobi runs for 5 seconds (\texttt{easy}) or 60 seconds (challenging). In the two root modes, if the root gives no incumbent, the run continues to the first incumbent, with a cap of 120 seconds. Each mode provides the pair $(\zlb, \zub)$ and $\delta_{\max} = \zub-\zlb$. \Cref{tab:closure} reports the closure of all three different modes. The analysis of the two ends uses the root mode as it is the natural starting point of a solver that has done its root work, and refers to the other modes where they differ.

\paragraph{Methods} 
Five methods are compared: the interval search with \method{FW} (\method{FWi}) and with \method{Pump} (\method{PUi}), the master alone (\method{MP'}), and the alternating search with \method{FW} (\method{FWa}) and with \method{Pump} (\method{PUa}). \method{MP'} is the joint formulation in its constrained form over $\setX$ (\Cref{def:joint_feasibility_problem}) and contains no first-order method. It shows what the first-order oracles add to the master and what they cost.

\paragraph{Parameters} 
The same parameters are used for all instances. In the alternating search, a round is split equally between the probe and the master for primal and dual side respectively, the probe value follows~\eqref{eq:adjusted_probe_value} with $\theta_0 = 0.5$ and $\theta_{\max} = 0.9$, and the smoothing uses $\rho = 0.01$. One LMO call is limited to 60 seconds, the LP relaxation to 120 seconds and the integer program of the seed cut to 15 seconds. All rows are scaled to unit norm for $\gamma$, and every cut is rebuilt from the unscaled data. Since \method{Pump} produces thousands of candidates, its cuts are added to master only when the candidate improved the right end. The tolerances follow those of Gurobi. Integrality is checked within $10^{-5}$, the master runs with zero gap, a multiplier is accepted as a cut if it is within $10^{-7}$ and a bracket is closed when $\deltaub - \deltalb \leq 10^{-6} \max\{1, |\zlb+\deltaub|\}$, which follows the relative gap of Gurobi.

\paragraph{Measurement} 
All quantities are measured in the bracket $[0, \delta_{\max}]$ with $\delta^*$ dividing the bracket into a left part $\delta^*/\delta_{\max}$ and a right part. We report
\begin{equation}\label{eq:measurement_delta_bracket}
    \text{left progress} = \frac{\deltalb}{\delta^*},
    \qquad
    \text{right progress} = \frac{\delta_{\max}-\deltaub}{\delta_{\max}-\delta^*},
    \qquad
    \text{closure} = 1 - \frac{\deltaub-\deltalb}{\delta_{\max}}
\end{equation}
so that the closure, the fraction of the seed's optimality gap that is closed, is the left part times the left progress plus the right part times the right progress. The same quantities are computed for Gurobi alone from its bound and incumbent after the same total time, so that within each seed mode all methods and Gurobi are measured in the same bracket. For \texttt{open} instances, $\delta^*$ is computed from the best known value, so the left progress is a lower estimate. Every right end is the value $V(\hat{x})$ of a candidate verified against the original file, and every left end is either an oracle certificate or the bound of the master. 

\subsection{Initial Strategies}\label{ssec:initial_strategies}

Before presenting the main results, we summarize in \Cref{tab:initial} the results of the interval search with four oracles and the joint formulation on eight instances from our initial study, with a time limit of 900 seconds. The oracles were the subgradient method (\textsc{subgrad}), the subgradient method with alternating projection for integer recovery (\textsc{subgrad\_rec}, which later becomes \method{Pump}), Frank-Wolfe over $\conv(\setX)$ (\method{FW}), and Frank-Wolfe with the cutoff row in the LMO (\textsc{fw\_cut}). Benders decomposition from \Cref{ssec:benders_decomposition} was run to completion on small instances as the exact reference. These runs are not compared with the main results. Gurobi alone closed the first four instances within 210 seconds and had the better right end on the others except on \texttt{tpl-tub-ws1617}.

\begin{table}[H]
\centering
\footnotesize
\setlength{\tabcolsep}{3.5pt}
\begin{tabular}{lrrrrrrrrrrrr}
\toprule
& \multicolumn{6}{c}{\textbf{left-end progress} (\%)} & \multicolumn{6}{c}{\textbf{right-end progress} (\%)} \\
\cmidrule(lr){2-7} \cmidrule(lr){8-13}
\textbf{Instance} & SG & SGr & FW & FWc & joint & Gurobi & SG & SGr & FW & FWc & Joint & Gurobi \\
\midrule
\texttt{map10} & 0 & 0 & 0 & 0 & 0 & 100 & 0 & \textbf{63.7} & 0 & 0 & 30.1 & 100 \\
\texttt{map18} & 0 & 0 & 0 & 0 & 0 & 100 & 15.1 & \textbf{75.7} & 0 & 0 & 33.6 & 100 \\
\texttt{map14860-20} & 0 & 0 & 0 & 0 & 0 & 100 & 12.4 & \textbf{87.6} & 52.8 & 13.0 & 59.6 & 100 \\
\texttt{istanbul-no-cutoff} & 0 & 0 & 0 & 0 & \textbf{0.8} & 100 & 0 & 0 & 75.5 & \textbf{100} & 81.8 & 100 \\
\texttt{van} & 0 & 0 & 0 & 0 & 0 & 0 & 0 & \textbf{97.4} & 47.6 & 87.6 & 0 & 99.6 \\
\texttt{probportfolio} & 0 & 0 & 0 & 0 & 0 & 12.4 & 0 & 0 & 0 & 0 & 0 & 78.0 \\
\texttt{tbfp-bigm} & 0 & 0 & 0 & 0 & 0 & 4.0 & 0 & 0 & 0 & 0 & 0 & 2.7 \\
\texttt{tpl-tub-ws1617} & 99.4 & 0 & 99.4 & 99.4 & \textbf{99.5} & 0 & 0 & \textbf{4.9} & 0 & 0 & 0 & 0 \\
\bottomrule
\end{tabular}
\caption{Initial study (900 seconds with a seed run of 5 or 60 seconds). SG: \method{subgrad}; SGr: \method{subgrad\_rec}; FW: \method{Frank-Wolfe}; FWc: \method{FW\_cut}; Joint: the joint formulation; Gurobi: Gurobi alone. Bold: best of the five methods.}
\label{tab:initial}
\end{table}

The following observations shaped the rest of the work.
\begin{romanenum}
    \item \textit{The right end} moved mostly through projections. \textsc{subgrad\_rec} was the best on five of the eight instances and Frank-Wolfe was the best only on \texttt{istanbul-no-cutoff}, where $r_G = 1$ makes the LMO cheap. Frank-Wolfe stopped after a few vertices elsewhere (\Cref{rm:failure_of_fw}) and~\Cref{ssec:cut_restricted_lmo} repairs. We observe that more candidates did not mean a better bracket: on \texttt{probportfolio} and \texttt{tbfp-bigm} thousands of candidates moved neither end.
    \item \textit{The left end} moved within the theory (\Cref{sssec:lower_bound_from_parametric_cuts}). On seven instances $z_{\text{LP}} < \zlb$, no oracle moved $\deltalb$ (\Cref{prop:ceiling}), and almost all Frank-Wolfe cuts had $\lambda_3 = 0$ (\Cref{sssec:lower_bound_from_parametric_cuts}). On \texttt{tpl-tub-ws1617}, three oracles certified 99.4\% of $\delta^*$ on the left end while Gurobi alone did not move its bound in 900 seconds.
    \item \textit{The joint formulation} lost the right end. On \texttt{van} it did not close the right end where the interval search closed $97.4\%$, and every left end improvement came from \method{MP'} or the objective cutoff row.
    \item \textit{The cost} was governed by structure and not by the MIPLIB difficulty status. The inner LP grows with $r_I$, and the LMO and the projection onto $\setX$ with $n$ and $r_G$.
\end{romanenum}
Therefore, the alternating search keeps the projection-based oracle, the Frank-Wolfe oracle with its repairs, and \method{MP'} from the joint formulation.  

\subsection{Full Computational Results}\label{ssec:computational_results}
In all 360 runs (5 methods, 24 instances, 3 seed modes) the bracket is valid, $\deltalb \leq \delta^* \leq \deltaub$ where $\delta^*$ is the best known value. Gurobi alone closes two instances within 300 seconds, both \texttt{easy}, and is faster than all our methods on them. \Cref{tab:closure} gives the closure of every instance in the three seed modes, and \Cref{ssec:full_computationl_results} gives both ends.

\begin{sidewaystable}
\centering
\footnotesize
\setlength{\tabcolsep}{2.5pt}
\begin{tabular}{lr|rrrrrr|rrrrrr|rrrrrr}
\toprule
& & \multicolumn{6}{c|}{\textbf{root-LP seed} (\%)} & \multicolumn{6}{c|}{\textbf{root seed} (\%)} & \multicolumn{6}{c}{\textbf{time seed} (\%)} \\
\textbf{Instance} & $m$ & \method{FWi} & \method{PUi} & \method{MP'} & \method{FWa} & \method{PUa} & \method{Gurobi} & \method{FWi} & \method{PUi} & \method{MP'} & \method{FWa} & \method{PUa} & \method{Gurobi} & \method{FWi} & \method{PUi} & \method{MP'} & \method{FWa} & \method{PUa} & \method{Gurobi} \\
\midrule
\texttt{fhnw-binschedule2} & 1 & 55.3 & 0 & 69.2 & 75.7 & \textbf{88.0} & 69.2 & 0 & 0 & 31.1 & 3.5 & \textbf{61.1} & 9.4 & 0 & 0 & \textbf{62.4} & 0 & 0 & 3.7 \\
\texttt{bppc6-06} & 2 & 94.8 & 93.6 & \textbf{97.3} & 96.3 & 95.9 & 96.3 & 0 & 0 & 0 & \textbf{13.6} & 0 & 13.6 & 0 & 0 & 0 & 0 & 0 & 0 \\
\texttt{bppc6-02} & 2 & 96.4 & 91.8 & \textbf{96.8} & 95.0 & \textbf{96.8} & 96.8 & 0 & 0 & \textbf{27.3} & 0 & 0 & 36.4 & \textbf{50.0} & 0 & 0 & \textbf{50.0} & 0 & 0 \\
\texttt{mkc} & 2 & \textbf{99.9} & 31.8 & \textbf{99.9} & \textbf{99.9} & \textbf{99.9} & 99.9 & 96.8 & 56.4 & \textbf{97.8} & 97.1 & 97.5 & 97.8 & 0 & 0 & 0 & 0 & 0 & 15.3 \\
\texttt{rvb-sub} & 2 & 97.7 & $<$0.1 & \textbf{99.5} & 99.1 & 99.1 & 97.7 & 0 & 0 & 21.1 & 0 & \textbf{59.4} & 0 & 0 & 0 & \textbf{0.3} & 0 & 0.1 & 0 \\
\texttt{gmut-76-40} & 6 & \textbf{$>$99.9} & 93.3 & \textbf{$>$99.9} & \textbf{$>$99.9} & \textbf{$>$99.9} & $>$99.9 & 54.8 & 0 & \textbf{90.8} & 90.0 & 73.5 & 80.7 & 0 & 0 & 0 & 0 & 0 & 10.1 \\
\texttt{gmut-76-50} & 6 & 99.9 & 66.0 & \textbf{$>$99.9} & \textbf{99.9} & 99.9 & 99.9 & 0 & 0 & 53.1 & 8.8 & \textbf{69.5} & 32.6 & 0 & 0 & 0 & 0 & 0 & 5.2 \\
\texttt{gmut-75-50} & 6 & \textbf{99.9} & 68.3 & \textbf{$>$99.9} & \textbf{$>$99.9} & \textbf{$>$99.9} & $>$99.9 & 0 & 0 & $<$0.1 & \textbf{41.9} & $<$0.1 & 55.8 & 0 & 0 & 0 & 0 & 0 & 20.1 \\
\texttt{core4284-1064} & 9 & 94.2 & 93.3 & \textbf{96.5} & 95.4 & 96.1 & 96.3 & 0 & \textbf{58.1} & 29.0 & 0 & 51.6 & 48.4 & 0 & \textbf{15.8} & 0 & 0 & \textbf{15.8} & 15.8 \\
\texttt{core2586-950} & 11 & 93.0 & 90.9 & \textbf{94.6} & 93.6 & 93.6 & 95.1 & 34.2 & 50.0 & 47.7 & 44.9 & \textbf{58.1} & 57.9 & 0 & \textbf{23.8} & 0 & 0 & \textbf{23.8} & 23.8 \\
\texttt{neos-4555749-wards} & 17 & 0 & 0 & \textbf{12.3} & 0.1 & 0.1 & 5.3 & 29.8 & 0.5 & \textbf{39.8} & 31.1 & 39.2 & 34.1 & 0 & 0 & 0 & 0 & \textbf{1.6} & 2.7 \\
\texttt{probportfolio} & 20 & 2.6 & 2.6 & 2.6 & 2.6 & \textbf{30.3} & 56.8 & 2.6 & \textbf{27.0} & 2.6 & 2.6 & 26.1 & 56.9 & 0 & 0 & 0 & 0 & \textbf{3.4} & 27.0 \\
\texttt{assign1-10-4} & 52 & 0 & \textbf{65.8} & 64.4 & 63.9 & 65.3 & 74.3 & 0 & \textbf{24.1} & 19.0 & 19.0 & 22.8 & 34.2 & 0 & 0 & 0 & 0 & 0 & 7.1 \\
\texttt{neos-5261882-treska} & 170 & 0 & 0 & \textbf{21.3} & 4.3 & 17.5 & 34.4 & 0 & 0 & 9.9 & 10.7 & \textbf{24.1} & 31.9 & 0 & 0 & \textbf{9.0} & 0 & 0 & 10.6 \\
\texttt{usAbbrv-8-25\_70} & 631 & 62.9 & 21.9 & 82.9 & \textbf{83.9} & 77.0 & 88.6 & 0 & 0 & 55.0 & \textbf{58.6} & 52.3 & 70.0 & 0 & 0 & 0 & \textbf{1.6} & 0 & 29.4 \\
\texttt{siena1} & 1{,}966 & 0 & \textbf{97.7} & 81.6 & 0 & 93.9 & 99.2 & 0 & \textbf{88.0} & 0 & 0 & 49.3 & 94.5 & 0 & \textbf{87.3} & 0 & 0 & 0 & 82.7 \\
\texttt{lr1dr02vc05v8a-t360} & 2{,}165 & 25.1 & \textbf{75.4} & 0 & 0 & 50.9 & 95.3 & 0.1 & 0.1 & 0.1 & 0.1 & \textbf{14.3} & 62.5 & 0 & 0 & 0 & 0 & 0 & 18.4 \\
\texttt{set3-16} & 2{,}595 & 10.1 & \textbf{67.2} & 65.6 & 63.8 & 64.4 & 95.2 & 0 & 16.6 & 0 & 0 & \textbf{19.6} & 81.3 & 0.3 & 0.3 & 0.3 & 0.3 & 0.3 & 20.6 \\
\texttt{gasprod1-1} & 6{,}867 & 0 & 26.6 & \textbf{87.0} & 49.6 & 49.1 & $>$99.9 & 0 & 0 & 0 & 0 & 0 & 76.3 & 0 & 0 & 0 & 0 & 0 & $<$0.1 \\
\texttt{van} & 12{,}289 & 82.6 & 96.4 & \textbf{98.1} & \textbf{98.1} & \textbf{98.1} & 98.1 & 0 & 0 & \textbf{18.2} & 0 & 0 & 18.2 & 87.9 & 97.7 & \textbf{98.1} & \textbf{98.1} & \textbf{98.1} & 98.1 \\
\texttt{neos-1423785} & 19{,}586 & 16.7 & \textbf{98.0} & 94.0 & 91.8 & 97.1 & 99.8 & 45.9 & \textbf{87.2} & 60.8 & 48.6 & 85.1 & 98.2 & 0 & 0 & 0 & 0 & 0 & 28.0 \\
\midrule
\texttt{mas74} & 1 & 99.7 & 98.6 & \textbf{$>$99.9} & 99.8 & 99.7 & $>$99.9 & 84.5 & 0 & \textbf{95.6} & 84.1 & 83.0 & $>$99.9 & 0 & 0 & \textbf{82.7} & 55.7 & 57.2 & $>$99.9 \\
\texttt{gmu-35-50} & 5 & \textbf{$>$99.9} & 99.1 & \textbf{$>$99.9} & \textbf{$>$99.9} & \textbf{$>$99.9} & $>$99.9 & 85.6 & 0 & 80.6 & \textbf{93.5} & 86.8 & 93.1 & 0 & 0 & \textbf{76.5} & 16.1 & 4.3 & 46.6 \\
\texttt{neos5} & 10 & \textbf{$>$99.9} & 82.2 & 93.4 & \textbf{$>$99.9} & 92.6 & 100 & \textbf{$>$99.9} & 37.5 & 66.2 & \textbf{$>$99.9} & 70.7 & 100 & 0 & 0 & 6.5 & \textbf{87.5} & 7.1 & 100 \\
\bottomrule
\end{tabular}
\caption{Bracket closure (\%) after 300 seconds in the three seed modes. \method{FWi}/\method{PUi}: interval search with \textsc{fw}/\textsc{pump}; \method{MP'}: the master alone; \method{FWa}/\method{PUa}: alternating search with \textsc{fw}/\textsc{pump}; \method{Gurobi}: \method{Gurobi} alone for the same total time. Bold: best of the five where they differ.}
\label{tab:closure}
\end{sidewaystable}

Different seed modes decide how much of the bracket is left on which side. The seed incumbent is weak in the root-LP and most of the bracket is from the right, so Gurobi alone and our best method close most of it. From the time seed Gurobi has already worked for 60 seconds and Gurobi alone made progress while on 9 of the 21 challenging instances none of our methods closes anything. The root seed is in between and separates the methods most clearly. Our best method closes more of the gap than Gurobi alone on 4 (root-LP), 6 (root) and 3 (time) of the 21 challenging instances. 

The results are organized by the number of continuous variables $m$ rather than by the MIPLIB status. In the root mode, on the 11 challenging instances with $m \leq 17$, our best method closes more of the bracket than Gurobi alone on six (\texttt{fhnw-binschdule2}, \texttt{rvb-sub}, \texttt{gmut-76-40}, \texttt{gmut-76-50}, \texttt{core4284-1064}, \texttt{neos-4555749-wards}). On the 10 instances with $m \geq 20$, Gurobi alone is ahead on nine and equal on one. No single method is the best throughout. Among the 20 challenging instances where some method closes part of the gap, \method{PUa} is the best or tied on seven, \method{MP'} and \method{PUi} on five, \method{FWa} on three and \method{FWi} on none. Where the master helps (small $m$), \method{MP'} and \method{PUa} are better, and where it does not (large $m$), \method{PUi} and \method{PUa} are.

\subsubsection{The Right End}\label{sssec:right_end}

\Cref{tab:right} gives the right-end progress in the root mode and where its incumbent came from. 
 The source of the incumbent depends on $m$. For $m \leq 17$, the best incumbent comes from the master on eight of the 11 challenging instances, and the master reaches the best known value on \texttt{fhnw-binschedule2} and \texttt{neos-4555749-wards}. For $m \geq 20$, \method{Pump} is the best method on six of the ten, while the master and Frank-Wolfe stay at or near the seed incumbent. Therefore, the first-order oracles are the primal engine where the master is not, on instances with a large continuous part. Our incumbent is better than that of Gurobi alone on six challenging instances, by the largest margins on \texttt{rvb-sub} (67.2\% vs. 0.0\%), \texttt{gmut-76-50} (58.6\% vs. 32.3\%) and \texttt{neos-4555749-wards} (100.0\% vs. 86.3\%). Gurobi alone is better or equal on every instance with $m \geq 20$.

\begin{table}[t]
\centering
\small
\begin{tabular}{lrrrrrrrl}
\toprule
\textbf{Instance} & $m$ & \method{FWi} & \method{PUi} & \method{MP'} & \method{FWa} & \method{PUa} & \method{Gurobi} & \method{Source} \\
\midrule
\texttt{fhnw-binschedule2} & 1 & 0 & 0 & \textbf{100} & 37.5 & 62.5 & 100 & Master \\
\texttt{bppc6-06} & 2 & 0 & 0 & 0 & \textbf{20.0} & 0 & 20.0 & Master \\
\texttt{bppc6-02} & 2 & 0 & 0 & \textbf{75.0} & 0 & 0 & 100 & Master \\
\texttt{mkc} & 2 & \textbf{$>$99.9} & 0 & \textbf{$>$99.9} & \textbf{$>$99.9} & \textbf{$>$99.9} & $>$99.9 & \method{FW}, Master \\
\texttt{rvb-sub} & 2 & 0 & 0 & 23.0 & 0 & \textbf{67.2} & 0 & Master \\
\texttt{gmut-76-40} & 6 & 70.8 & 0 & \textbf{89.0} & 88.0 & 85.2 & 85.5 & Master \\
\texttt{gmut-76-50} & 6 & 0 & 0 & 37.0 & 0 & \textbf{58.6} & 32.3 & Master \\
\texttt{gmut-75-50} & 6 & 0 & 0 & 0 & \textbf{59.2} & 0 & 67.2 & \method{FW} \\
\texttt{core4284-1064} & 9 & 0 & \textbf{75.0} & 37.5 & 0 & 66.7 & 62.5 & \method{Pump} \\
\texttt{core2586-950} & 11 & 43.3 & 63.3 & 60.0 & 56.7 & \textbf{73.3} & 70.0 & \method{Pump} \\
\texttt{neos-4555749-wards} & 17 & 75.4 & 1.1 & \textbf{100.0} & 75.4 & 90.0 & 86.3 & Master \\
\texttt{probportfolio} & 20 & 5.2 & \textbf{53.5} & 5.2 & 5.2 & 51.8 & 88.9 & \method{Pump} \\
\texttt{assign1-10-4} & 52 & 0 & \textbf{95.0} & 75.0 & 75.0 & 90.0 & 100 & \method{Pump} \\
\texttt{neos-5261882-treska} & 170 & 0 & 0 & 0 & 37.7 & \textbf{55.5} & 80.1 & Master \\
\texttt{usAbbrv-8-25\_70} & 631 & 0 & 0 & \textbf{93.3} & \textbf{93.3} & \textbf{93.3} & 93.3 & Master \\
\texttt{siena1} & 1{,}966 & 0 & \textbf{88.1} & 0 & 0 & 49.3 & 94.6 & \method{Pump} \\
\texttt{lr1dr02vc05v8a-t360} & 2{,}165 & 0.1 & 0.1 & 0.1 & 0.1 & \textbf{14.4} & 62.7 & \method{Pump} \\
\texttt{set3-16} & 2{,}595 & 0 & 20.6 & 0 & 0 & \textbf{24.2} & 93.5 & \method{Pump} \\
\texttt{gasprod1-1} & 6{,}867 & 0 & 0 & 0 & 0 & 0 & 99.7 & -- \\
\texttt{van} & 12{,}289 & 0 & 0 & \textbf{48.5} & 0 & 0 & 48.5 & Master \\
\texttt{neos-1423785} & 19{,}586 & 50.8 & \textbf{96.5} & 67.3 & 53.8 & 94.2 & 99.8 & \method{Pump} \\
\midrule
\texttt{mas74} & 1 & \textbf{$>$99.9} & 0 & \textbf{$>$99.9} & \textbf{$>$99.9} & \textbf{$>$99.9} & $>$99.9 & \method{FW}, Master \\
\texttt{gmu-35-50} & 5 & 88.9 & 0 & 82.9 & \textbf{96.4} & 89.5 & 96.0 & Master \\
\texttt{neos5} & 10 & 100 & 100 & 100 & 100 & 100 & 100 & \method{FW}, \method{Pump}, Master \\
\bottomrule
\end{tabular}
\caption{Right-end progress (\%) after 300 seconds from the root seed. source: states source(s) of the best incumbent among the five methods. Bold states the best of the five.}
\label{tab:right}
\end{table}

\subsubsection{The Left End}\label{sssec:left_end}
\Cref{tab:left} gives the left-end progress in the root mode of every instance on which some method moved the left end.

\begin{table}[H]
\centering
\small
\begin{tabular}{llrrrrrrr}
\toprule
\textbf{Instance} & \textbf{status} & $m$ & \method{FWi} & \method{PUi} & \method{MP'} & \method{FWa} & \method{PUa} & \method{Gurobi} \\
\midrule
\texttt{fhnw-binschedule2} & open & 1 & 0 & 0 & 24.0 & 0 & \textbf{61.0} & 0 \\
\texttt{rvb-sub} & hard & 2 & 0 & 0 & \textbf{6.6} & 0 & 1.3 & 0 \\
\texttt{gmut-76-40} & open & 6 & 0 & 0 & \textbf{96.8} & \textbf{96.8} & 33.5 & 64.2 \\
\texttt{gmut-76-50} & open & 6 & 0 & 0 & 98.0 & 33.2 & \textbf{99.8} & 33.2 \\
\texttt{core2586-950} & open & 11 & 0 & 0 & \textbf{1.4} & 0.9 & 0.9 & 12.5 \\
\texttt{neos-4555749-wards} & open & 17 & 0 & 0 & 0.4 & 2.1 & \textbf{2.7} & 0 \\
\texttt{neos-5261882-treska} & hard & 170 & 0 & 0 & \textbf{13.9} & 0 & 11.7 & 12.8 \\
\texttt{usAbbrv-8-25\_70} & hard & 631 & 0 & 0 & 32.0 & \textbf{37.7} & 27.7 & 56.0 \\
\texttt{mas74} & easy & 1 & 70.3 & 0 &\textbf{91.6} & 69.5 & 67.4 & 100 \\
\texttt{gmu-35-50} & easy & 5 & 0 & 0 & \textbf{20.5} & 18.0 & 17.9 & 18.7 \\
\texttt{neos5} & easy & 10 & \textbf{$>$99.9} & 0 & 46.0 & \textbf{$>$99.9} & 53.1 & 100 \\
\bottomrule
\end{tabular}
\caption{Left-end progress (\%) after 300 seconds from the root seed on every instance where some configuration moved the left end. Bold states best of the five.}
\label{tab:left}
\end{table}

 The left end moves on eight of the 21 challenging instances, all with $m \leq 631$, and on none of the six with $m \geq 1966$. The interval search with \method{Pump} never moves it, matching the theory on the ceiling of $\setX_R$ prediction, and the interval search with \method{FW} moves only on the \texttt{easy} instances through LMO domains. On the challenging instances every improvement of the left end comes from the master tree, alone or within an alternating search method, and none from a first-order certificate. This aligns with~\Cref{prop:ceiling} since from the root seed, $\zlb \geq z_{\text{LP}}$ all 24 instances, so the ceiling of $\setX_R$ is zero and only an integer program over the cuts can break it.

Within the same total time, we obtain better left end than that of Gurobi alone on six instances which Gurobi does not close. For example, on the \texttt{open} instance \texttt{fhnw-binschedule2}, Gurobi alone does not move from the seed in 300 seconds, while our best method certifies $61\%$ of $\delta^*$ (2367.5 vs. 2273, with $z^* \leq 2428$) in all three modes. On the \texttt{gmut} instances, the improvement is large in the root-LP and root modes with the master alone certifying 96.8\% and within \method{PUa} 99.8\% of $\delta^*$. The six instances have a small continuous part ($m\ \leq 17$, except \texttt{neos-5261882-treska}). On \texttt{probportfolio}, \texttt{van}, \texttt{gasprod1-1}, \texttt{siena1} and \texttt{lr1dr02vc05v8a-t360}, almost every point of the master has no feasibility in $y$, resulting in a feasibility cut with $\lambda_3 = 0$, which excludes the point but cannot move the left end. For example, on \texttt{probportfolio} the master generates $2.0 \times 10^4$ feasibility cuts and just one optimality cut. On \texttt{neos-1423785}, the cuts are optimality cuts but the master tests only 600 candidates in 300 seconds because the time goes to the LPs in $y$ (\Cref{sssec:counts_per_method}). Lastly, the master learns only from the candidates it finds, so it does not move the left end when it finds infeasible points and no new feasible ones.

\subsubsection{Alternating Search Contribution}\label{sssec:alternating_search_contribution}
The alternating search is better than two oracles alone on some instances and worse on others, depending on what the oracle costs relative to the master. With \method{Pump}, \method{PUa} is better than both parts, i.e. than $\max\{ \method{PUi}, \method{MP'}\}$, on seven challenging instances. For example, on \texttt{gmut-76-50}, the candidates of \method{Pump} enter the master with optimality cuts and the master with half of the time certifies more than \method{MP'} alone with the entire time (38 vs. 29 optimality cuts). When the gain is on the right end, the candidates of \method{Pump} and master together perform better than either alone. This is exactly what it was designed for. \method{PUa} is worse when one side does all the work and the other only takes time, for example on \texttt{van}, where the master alone improves the incumbent. 

With Frank-Wolfe, \method{FWa} is better than both parts, i.e. than $\max\{\method{FWi}, \method{MP'}\}$, on four challenging instances and worse on eleven. The reason is the cost of the oracle. On the instances with a large integer part, one LMO is an integer program over $\setX$ that takes most of the time and Frank-Wolfe runs at most four iterations within \method{FWa} on \texttt{fhnw-binschedule2}, \texttt{mkc} and \texttt{gmut} instances, so that \method{FWa} becomes the master with half of the time. The oracle contributes where the LMO is cheap. For example, \texttt{usAbbrv-8-25\_70} $(n = 1681)$, Frank-Wolfe completes 759 iterations within \method{FWa}, where it has the best left end of the five, and on \texttt{gmut-75-50} its vertex is the best incumbent. 

Therefore, the alternating search is the master with a primal oracle that contributes candidates and optimality cuts with half of the time. It contributes when the oracle is cheap relative to the master and its candidates carry optimality cuts, which is \method{Pump} in our runs on instances with a small continuous part.

\subsubsection{Counts per Method}\label{sssec:counts_per_method}

\Cref{tab:counts} shows what each method does in 300 seconds and where its time goes, in median, over the 24 instances in the root mode.

\begin{table}[H]
\centering
\small
\setlength{\tabcolsep}{4pt}
\begin{tabular}{lrrrrrrrrr}
\toprule
& \multicolumn{6}{c}{\textbf{counts (median per run)}} & \multicolumn{3}{c}{\textbf{time spent (\%, median)}} \\
\textbf{Method} & points & $V$ LPs & LMO & FW iter. & \textsc{pump} rounds & nodes & IP & LP & tree \\
\midrule
FWi & 26 & 26 & 27 & 25 & -- & -- & 100 & 0 & 0 \\
PUi & 444 & 444 & -- & -- & 1{,}658 & -- & 21 & 76 & 0 \\
$MP'$ & 220 & 220 & -- & -- & -- & 24{,}194 & 0 & 0 & 100 \\
FWa & 197 & 197 & 16 & 12 & -- & 5{,}642 & 50 & 0 & 50 \\
PUa & 714 & 714 & -- & -- & 862 & 7{,}366 & 10 & 38 & 50 \\
\bottomrule
\end{tabular}
\caption{What each method does in 300 seconds (median over the 24 instances). points: distinct integer points tested by $V$; LMO: integer programs of the Frank-Wolfe oracle; FW iter.: Frank-Wolfe iterations; \textsc{pump} rounds: projections onto $\setX$; nodes: nodes of the master tree. Time spent in integer programs of the oracle (LMO and the projection onto $\setX$), in LPs (the smoothed dual, $V$, and the LP of \textsc{pump}) and in the master tree.}
\label{tab:counts}
\end{table}

 The interval search with Frank-Wolfe spends all of its time in the integer programs of the LMO, with a median of 27 LMO calls and 25 iterations per run. \method{Pump} completes a median of 1658 rounds and spends about 76\% of its time in LPs and one fifth in the projection onto $\setX$. The master processes a median of 24194 nodes and tests 220 candidates, and the alternating methods spend half of their time in the master by design and the rest is split between IPs and LPs. Therefore, the cost is governed by $n, r_G$ on the integer side and by $m, r_I$ on the continuous side, as in the initial study, and $\conv(\setX)$ is reached only through integer programs.

\section{Conclusions}
\label{sec:conclusion}
The motivation of this work was to investigate whether cheap first-order methods can obtain information on a mixed-integer program that the solver does not obtain in the same time, which matters most on \texttt{hard} and \texttt{open} instances. To do so, we reformulate optimization as a parametric feasibility problem by moving the objective into the constraint system as one additional row with a perturbed right-hand side, so that closing the optimality gap becomes locating the optimal perturbation in a bracket with two ends moved by different mechanisms. The inner level of the framework is one polyhedral cone, from which we obtain a parametric cut valid at every $\delta$ and an infeasibility measure $\gamma$ whose dual solution is a value, a direction and a cut altogether.

The three strategies were developed in order, each shortcoming motivating the next. The interval search has a direction at every probe but its first-order oracles provide insights on one side only. The joint formulation removes the search, but it has a ceiling, that is fixed before the run over a convex relaxation, which it cannot pass. Breaking the ceiling requires the cuts to be applied to the integer points, which is the constrained joint formulation over $\setX$ and the alternating search combines it with the oracles through one cut pool. The first-order methods provide the direction of the search for candidates, decide which point of a master is tested next, and provide cuts to the master.

\subsection{Summary of Findings}\label{ssec:summary_of_findings}
The experiments support the following:
\begin{romanenum}
    \item \textit{Against the solver}. With the same total time from the root seed, the bracket is tighter than Gurobi alone on six \texttt{hard} and \texttt{open} instances, all with at most 17 continuous variables. On four of them both ends are better. The left end is above Gurobi's bound on \texttt{fhnw-binschedule2}, \texttt{rvb-sub}, \texttt{neos-4555749-wards} in all three seed modes, and on the \texttt{gmut} instances it certifies almost the whole gap in two modes, including 99.7\% of the gap of \texttt{gmut-75-50}. Gurobi is faster on every instance it closes.
    \item \textit{Each end}. The left end behavior matches the theory. No certificate over a fixed relaxation passed its ceiling. In the root mode every positive result came from the master. The failures of the master can be identified in three ways: feasibility cuts with $\lambda_3 =0$, time spent in the LPs in $y$, and too few integer points when the seed incumbent is already good. For the right end, \method{Pump} is our best finder on instances with large $m$, while the master finds the incumbent when $m$ is small.
    \item \textit{The alternating search}. It performs well when the oracle is cheap and its candidates contribute optimality cuts such as \method{Pump} on small $m$. Frank-Wolfe is limited by its LMO, which takes up the whole time budget in a few iterations on a large integer part.
\end{romanenum}

 The framework is not designed as a competitor to the solver. What it offers is a decomposition in which first-order oracles guided by $\gamma$ act as the primal engine, an exact cut-restricted master turns the cuts into a certified bound, and a theory that states in advance what each side can certify on which instances. This gives inexact methods for mixed-integer programming a way to be assessed before they are run. 

\subsection{Extensions and Future Works}\label{ssec:future_works}
The evidence in~\Cref{sec:computational} suggests several directions in how the first-order methods could play a larger role in closing the optimality gap of the mixed-integer programs. Although the methods are limited in exactness, their simplicity and low per-iteration cost are advantages exactly where branch-and-bound is weakest. 

\begin{romanenum}
    \item \textit{Alternating feedback with the solver}. Rather than rounding or projecting, the fractional iterate could be entered to the solver as a warm start every fixed number of iterations, so that the candidate is produced by the solver while the first-order method works on the direction. (\Cref{rm:handing_back_to_the_solver}).
    \item \textit{More information from the seed run}. This study only uses the incumbent and bounds from the seed run, but branch-and-bound also produces a presolved domain and root cuts. Both are valid for $\setX$, so both the projection and the LMO could work within a tighter set.
    \item \textit{Stronger cut selection for the left end}. Only cuts with $\lambda_3 > 0$ can move the left end, so cuts need to be selected more strategically.
    \item \textit{Cheaper linear minimization oracle}. Blended pairwise conditional gradients (BPCG) with active and shadow sets~\cite{Hendrych2025} reuse vertices and could reduce the number of integer programs of the Frank-Wolfe oracle, which is its bottleneck.
\end{romanenum}

{
\newrefcontext[sorting=nyt]
\printbibliography
}


\begin{appendices}
    
\section{Detailed Numerical Tables}\label{ssec:full_computationl_results}

\begin{sidewaystable}
\centering
\scriptsize
\setlength{\tabcolsep}{1.4pt}
\begin{tabular}{llrrrrrrrrrrrrrrrrrrrrr}
\toprule
& & & & & \multicolumn{6}{c}{\textbf{left-end progress} (\%)} & \multicolumn{6}{c}{\textbf{right-end progress} (\%)} & \multicolumn{6}{c}{\textbf{bracket closure} (\%)} \\
\cmidrule(lr){6-11} \cmidrule(lr){12-17} \cmidrule(lr){18-23}
\textbf{Instance} & \textbf{status} & $n$ & $m$ & \textbf{seed (s)} & FWi & PUi & $MP'$ & FWa & PUa & Gurobi & FWi & PUi & $MP'$ & FWa & PUa & Gurobi & FWi & PUi & $MP'$ & FWa & PUa & Gurobi \\
\midrule
\texttt{fhnw-binschedule2} & open & 30{,}972 & 1 & 0.3 & 0 & 0 & 0 & 21.2 & \textbf{61.0} & 0 & 79.9 & 0 & \textbf{100} & \textbf{100} & \textbf{100} & 100 & 55.3 & 0 & 69.2 & 75.7 & \textbf{88.0} & 69.2 \\
\texttt{bppc6-06} & open & 3{,}920 & 2 & 0.2 & 0 & 0 & 0 & 0 & 0 & 0 & 96.1 & 94.9 & \textbf{98.6} & 97.6 & 97.2 & 97.6 & 94.8 & 93.6 & \textbf{97.3} & 96.3 & 95.9 & 96.3 \\
\texttt{bppc6-02} & hard & 4{,}782 & 2 & 0.2 & 0 & 0 & 0 & 0 & 0 & 0 & 99.5 & 94.8 & \textbf{100} & 98.1 & \textbf{100} & 100 & 96.4 & 91.8 & \textbf{96.8} & 95.0 & \textbf{96.8} & 96.8 \\
\texttt{mkc} & hard & 5{,}323 & 2 & 0.0 & 97.7 & 97.7 & \textbf{98.1} & 97.7 & 97.7 & 98.4 & \textbf{$>$99.9} & 27.5 & \textbf{$>$99.9} & \textbf{$>$99.9} & \textbf{$>$99.9} & $>$99.9 & \textbf{99.9} & 31.8 & \textbf{99.9} & \textbf{99.9} & \textbf{99.9} & 99.9 \\
\texttt{rvb-sub} & hard & 33{,}763 & 2 & 1.0 & 0.1 & 0.1 & \textbf{5.1} & 3.0 & 1.9 & 2.2 & 98.0 & 0 & \textbf{99.7} & 99.4 & 99.4 & 98.0 & 97.7 & $<$0.1 & \textbf{99.5} & 99.1 & 99.1 & 97.7 \\
\texttt{gmut-76-40} & open & 24{,}332 & 6 & 0.3 & 0 & 0 & \textbf{96.8} & 74.7 & \textbf{96.8} & 64.2 & \textbf{$>$99.9} & 93.4 & \textbf{$>$99.9} & \textbf{$>$99.9} & \textbf{$>$99.9} & $>$99.9 & \textbf{$>$99.9} & 93.3 & \textbf{$>$99.9} & \textbf{$>$99.9} & \textbf{$>$99.9} & $>$99.9 \\
\texttt{gmut-76-50} & open & 68{,}859 & 6 & 0.8 & 0 & 0 & \textbf{98.0} & 4.0 & 1.8 & 33.2 & \textbf{99.9} & 66.0 & \textbf{$>$99.9} & \textbf{$>$99.9} & \textbf{99.9} & 99.9 & 99.9 & 66.0 & \textbf{$>$99.9} & \textbf{99.9} & 99.9 & 99.9 \\
\texttt{gmut-75-50} & hard & 68{,}859 & 6 & 0.9 & 0 & 0 & 83.3 & $<$0.1 & \textbf{99.7} & 28.2 & \textbf{$>$99.9} & 68.3 & \textbf{$>$99.9} & \textbf{$>$99.9} & \textbf{$>$99.9} & $>$99.9 & \textbf{99.9} & 68.3 & \textbf{$>$99.9} & \textbf{$>$99.9} & \textbf{$>$99.9} & $>$99.9 \\
\texttt{core4284-1064} & open & 21{,}705 & 9 & 6.4 & 0 & 0 & 0 & 0 & 0 & 0 & 95.8 & 94.8 & \textbf{98.1} & 96.9 & 97.6 & 97.9 & 94.2 & 93.3 & \textbf{96.5} & 95.4 & 96.1 & 96.3 \\
\texttt{core2586-950} & open & 13{,}215 & 11 & 3.4 & 0 & 0 & \textbf{2.2} & 0 & 0 & 12.5 & 95.3 & 93.1 & \textbf{96.9} & 96.0 & 96.0 & 97.2 & 93.0 & 90.9 & \textbf{94.6} & 93.6 & 93.6 & 95.1 \\
\texttt{neos-4555749-wards} & open & 89{,}130 & 17 & 18.5 & 0 & 0 & \textbf{5.3} & 0.1 & 0.1 & 3.0 & 0 & 0 & \textbf{72.5} & 0 & 0 & 25.0 & 0 & 0 & \textbf{12.3} & 0.1 & 0.1 & 5.3 \\
\texttt{probportfolio} & hard & 300 & 20 & 3.9 & 0 & 0 & 0 & 0 & 0 & 24.1 & 5.2 & 5.2 & 5.2 & 5.2 & \textbf{59.9} & 88.9 & 2.6 & 2.6 & 2.6 & 2.6 & \textbf{30.3} & 56.8 \\
\texttt{assign1-10-4} & open & 520 & 52 & 0.2 & 0 & 0 & 0 & 0 & 0 & 23.5 & 0 & \textbf{99.3} & 97.0 & 96.3 & 98.5 & 100 & 0 & \textbf{65.8} & 64.4 & 63.9 & 65.3 & 74.3 \\
\texttt{neos-5261882-treska} & hard & 2{,}730 & 170 & 1.7 & 0 & 0 & \textbf{26.0} & 0 & 21.4 & 26.5 & 0 & 0 & 0 & \textbf{23.9} & 0 & 70.2 & 0 & 0 & \textbf{21.3} & 4.3 & 17.5 & 34.4 \\
\texttt{usAbbrv-8-25\_70} & hard & 1{,}681 & 631 & 0.0 & 0 & 0 & 28.0 & \textbf{40.3} & 15.3 & 56.0 & 82.5 & 28.8 & \textbf{100} & 97.5 & 96.2 & 98.8 & 62.9 & 21.9 & 82.9 & \textbf{83.9} & 77.0 & 88.6 \\
\texttt{siena1} & open & 11{,}775 & 1{,}966 & 3.2 & 0 & 0 & 0 & 0 & 0 & 12.8 & 0 & \textbf{97.7} & 81.6 & 0 & 93.9 & 99.3 & 0 & \textbf{97.7} & 81.6 & 0 & 93.9 & 99.2 \\
\texttt{lr1dr02vc05v8a-t360} & open & 18{,}645 & 2{,}165 & 4.1 & 0 & 0 & 0 & 0 & 0 & 10.3 & 25.2 & \textbf{75.5} & 0 & 0 & 50.9 & 95.4 & 25.1 & \textbf{75.4} & 0 & 0 & 50.9 & 95.3 \\
\texttt{set3-16} & open & 1{,}424 & 2{,}595 & 0.0 & 0 & 0 & 0 & 0 & 0 & 53.1 & 10.9 & \textbf{72.5} & 70.8 & 68.9 & 69.5 & 98.6 & 10.1 & \textbf{67.2} & 65.6 & 63.8 & 64.4 & 95.2 \\
\texttt{gasprod1-1} & open & 4{,}053 & 6{,}867 & 0.4 & 0 & 0 & 0 & 0 & 0 & 98.2 & 0 & 27.3 & \textbf{89.3} & 51.0 & 50.4 & $>$99.9 & 0 & 26.6 & \textbf{87.0} & 49.6 & 49.1 & $>$99.9 \\
\texttt{van} & hard & 192 & 12{,}289 & 14.3 & 0 & 0 & 0 & 0 & 0 & 0 & 83.8 & 97.8 & \textbf{99.5} & \textbf{99.5} & \textbf{99.5} & 99.5 & 82.6 & 96.4 & \textbf{98.1} & \textbf{98.1} & \textbf{98.1} & 98.1 \\
\texttt{neos-1423785} & open & 1{,}920 & 19{,}586 & 0.5 & 0 & 0 & 0 & 0 & 0 & 90.2 & 17.0 & \textbf{99.6} & 95.6 & 93.3 & 98.8 & $>$99.9 & 16.7 & \textbf{98.0} & 94.0 & 91.8 & 97.1 & 99.8 \\
\texttt{mas74} & easy & 150 & 1 & 0.0 & 70.6 & 0 & \textbf{$>$99.9} & 72.8 & 70.5 & 100 & 99.9 & 99.5 & \textbf{$>$99.9} & \textbf{$>$99.9} & \textbf{$>$99.9} & $>$99.9 & 99.7 & 98.6 & \textbf{$>$99.9} & 99.8 & 99.7 & $>$99.9 \\
\texttt{gmu-35-50} & easy & 1{,}914 & 5 & 0.0 & 0 & 0 & 38.5 & \textbf{48.6} & 23.6 & 18.7 & \textbf{$>$99.9} & 99.1 & \textbf{$>$99.9} & \textbf{$>$99.9} & \textbf{$>$99.9} & $>$99.9 & \textbf{$>$99.9} & 99.1 & \textbf{$>$99.9} & \textbf{$>$99.9} & \textbf{$>$99.9} & $>$99.9 \\
\texttt{neos5} & easy & 53 & 10 & 0.0 & \textbf{$>$99.9} & 2.1 & 63.9 & \textbf{99.9} & 59.5 & 100 & 100 & 100 & 100 & 100 & 100 & 100 & \textbf{$>$99.9} & 82.2 & 93.4 & \textbf{$>$99.9} & 92.6 & 100 \\
\bottomrule
\end{tabular}
\caption{Full results from the root-LP seed (300 seconds). Bold: best of the five methods.}
\label{tab:full_rootlp}
\end{sidewaystable}

\begin{sidewaystable}
\centering
\scriptsize
\setlength{\tabcolsep}{1.4pt}
\begin{tabular}{llrrrrrrrrrrrrrrrrrrrrr}
\toprule
& & & & & \multicolumn{6}{c}{\textbf{left-end progress} (\%)} & \multicolumn{6}{c}{\textbf{right-end progress} (\%)} & \multicolumn{6}{c}{\textbf{bracket closure} (\%)} \\
\cmidrule(lr){6-11} \cmidrule(lr){12-17} \cmidrule(lr){18-23}
\textbf{Instance} & \textbf{status} & $n$ & $m$ & \textbf{seed (s)} & FWi & PUi & $MP'$ & FWa & PUa & Gurobi & FWi & PUi & $MP'$ & FWa & PUa & Gurobi & FWi & PUi & $MP'$ & FWa & PUa & Gurobi \\
\midrule
\texttt{fhnw-binschedule2} & open & 30{,}972 & 1 & 12.3 & 0 & 0 & 24.0 & 0 & \textbf{61.0} & 0 & 0 & 0 & \textbf{100} & 37.5 & 62.5 & 100 & 0 & 0 & 31.1 & 3.5 & \textbf{61.1} & 9.4 \\
\texttt{bppc6-06} & open & 3{,}920 & 2 & 3.6 & 0 & 0 & 0 & 0 & 0 & 0 & 0 & 0 & 0 & \textbf{20.0} & 0 & 20.0 & 0 & 0 & 0 & \textbf{13.6} & 0 & 13.6 \\
\texttt{bppc6-02} & hard & 4{,}782 & 2 & 4.0 & 0 & 0 & 0 & 0 & 0 & 0 & 0 & 0 & \textbf{75.0} & 0 & 0 & 100 & 0 & 0 & \textbf{27.3} & 0 & 0 & 36.4 \\
\texttt{mkc} & hard & 5{,}323 & 2 & 0.3 & 94.6 & 94.6 & \textbf{96.3} & 95.2 & 95.8 & 96.3 & \textbf{$>$99.9} & 0 & \textbf{$>$99.9} & \textbf{$>$99.9} & \textbf{$>$99.9} & $>$99.9 & 96.8 & 56.4 & \textbf{97.8} & 97.1 & 97.5 & 97.8 \\
\texttt{rvb-sub} & hard & 33{,}763 & 2 & 5.1 & 0 & 0 & \textbf{6.6} & 0 & 1.3 & 0 & 0 & 0 & 23.0 & 0 & \textbf{67.2} & 0 & 0 & 0 & 21.1 & 0 & \textbf{59.4} & 0 \\
\texttt{gmut-76-40} & open & 24{,}332 & 6 & 4.2 & 0 & 0 & \textbf{96.8} & \textbf{96.8} & 33.5 & 64.2 & 70.8 & 0 & \textbf{89.0} & 88.0 & 85.2 & 85.5 & 54.8 & 0 & \textbf{90.8} & 90.0 & 73.5 & 80.7 \\
\texttt{gmut-76-50} & open & 68{,}859 & 6 & 7.5 & 0 & 0 & 98.0 & 33.2 & \textbf{99.8} & 33.2 & 0 & 0 & 37.0 & 0 & \textbf{58.6} & 32.3 & 0 & 0 & 53.1 & 8.8 & \textbf{69.5} & 32.6 \\
\texttt{gmut-75-50} & hard & 68{,}859 & 6 & 6.7 & 0 & 0 & $<$0.1 & $<$0.1 & $<$0.1 & 28.2 & 0 & 0 & 0 & \textbf{59.2} & 0 & 67.2 & 0 & 0 & $<$0.1 & \textbf{41.9} & $<$0.1 & 55.8 \\
\texttt{core4284-1064} & open & 21{,}705 & 9 & 26.0 & 0 & 0 & 0 & 0 & 0 & 0 & 0 & \textbf{75.0} & 37.5 & 0 & 66.7 & 62.5 & 0 & \textbf{58.1} & 29.0 & 0 & 51.6 & 48.4 \\
\texttt{core2586-950} & open & 13{,}215 & 11 & 12.6 & 0 & 0 & \textbf{1.4} & 0.9 & 0.9 & 12.5 & 43.3 & 63.3 & 60.0 & 56.7 & \textbf{73.3} & 70.0 & 34.2 & 50.0 & 47.7 & 44.9 & \textbf{58.1} & 57.9 \\
\texttt{neos-4555749-wards} & open & 89{,}130 & 17 & 20.5 & 0 & 0 & 0.4 & 2.1 & \textbf{2.7} & 0 & 75.4 & 1.1 & \textbf{100} & 75.4 & 95.0 & 86.3 & 29.8 & 0.5 & \textbf{39.8} & 31.1 & 39.2 & 34.1 \\
\texttt{probportfolio} & hard & 300 & 20 & 3.8 & 0 & 0 & 0 & 0 & 0 & 24.1 & 5.2 & \textbf{53.5} & 5.2 & 5.2 & 51.8 & 88.9 & 2.6 & \textbf{27.0} & 2.6 & 2.6 & 26.1 & 56.9 \\
\texttt{assign1-10-4} & open & 520 & 52 & 2.6 & 0 & 0 & 0 & 0 & 0 & 11.9 & 0 & \textbf{95.0} & 75.0 & 75.0 & 90.0 & 100 & 0 & \textbf{24.1} & 19.0 & 19.0 & 22.8 & 34.2 \\
\texttt{neos-5261882-treska} & hard & 2{,}730 & 170 & 34.2 & 0 & 0 & \textbf{13.9} & 0 & 11.7 & 12.8 & 0 & 0 & 0 & 37.7 & \textbf{55.5} & 80.1 & 0 & 0 & 9.9 & 10.7 & \textbf{24.1} & 31.9 \\
\texttt{usAbbrv-8-25\_70} & hard & 1{,}681 & 631 & 0.4 & 0 & 0 & 32.0 & \textbf{37.7} & 27.7 & 56.0 & 0 & 0 & \textbf{93.3} & \textbf{93.3} & \textbf{93.3} & 93.3 & 0 & 0 & 55.0 & \textbf{58.6} & 52.3 & 70.0 \\
\texttt{siena1} & open & 11{,}775 & 1{,}966 & 21.2 & 0 & 0 & 0 & 0 & 0 & 0 & 0 & \textbf{88.1} & 0 & 0 & 49.3 & 94.6 & 0 & \textbf{88.0} & 0 & 0 & 49.3 & 94.5 \\
\texttt{lr1dr02vc05v8a-t360} & open & 18{,}645 & 2{,}165 & 16.7 & 0 & 0 & 0 & 0 & 0 & 2.2 & 0.1 & 0.1 & 0.1 & 0.1 & \textbf{14.4} & 62.7 & 0.1 & 0.1 & 0.1 & 0.1 & \textbf{14.3} & 62.5 \\
\texttt{set3-16} & open & 1{,}424 & 2{,}595 & 0.7 & 0 & 0 & 0 & 0 & 0 & 30.1 & 0 & 20.6 & 0 & 0 & \textbf{24.2} & 93.5 & 0 & 16.6 & 0 & 0 & \textbf{19.6} & 81.3 \\
\texttt{gasprod1-1} & open & 4{,}053 & 6{,}867 & 1.1 & 0 & 0 & 0 & 0 & 0 & $<$0.1 & 0 & 0 & 0 & 0 & 0 & 99.7 & 0 & 0 & 0 & 0 & 0 & 76.3 \\
\texttt{van} & hard & 192 & 12{,}289 & 120.0 & 0 & 0 & 0 & 0 & 0 & 0 & 0 & 0 & \textbf{48.5} & 0 & 0 & 48.5 & 0 & 0 & \textbf{18.2} & 0 & 0 & 18.2 \\
\texttt{neos-1423785} & open & 1{,}920 & 19{,}586 & 1.2 & 0 & 0 & 0 & 0 & 0 & 83.3 & 50.8 & \textbf{96.5} & 67.3 & 53.8 & 94.2 & 99.8 & 45.9 & \textbf{87.2} & 60.8 & 48.6 & 85.1 & 98.2 \\
\texttt{mas74} & easy & 150 & 1 & 0.2 & 70.3 & 0 & \textbf{91.6} & 69.5 & 67.4 & 100 & \textbf{$>$99.9} & 0 & \textbf{$>$99.9} & \textbf{$>$99.9} & \textbf{$>$99.9} & $>$99.9 & 84.5 & 0 & \textbf{95.6} & 84.1 & 83.0 & $>$99.9 \\
\texttt{gmu-35-50} & easy & 1{,}914 & 5 & 0.1 & 0 & 0 & \textbf{20.5} & 18.0 & 17.9 & 18.7 & 88.9 & 0 & 82.9 & \textbf{96.4} & 89.5 & 96.0 & 85.6 & 0 & 80.6 & \textbf{93.5} & 86.8 & 93.1 \\
\texttt{neos5} & easy & 53 & 10 & 0.0 & \textbf{$>$99.9} & 0 & 46.0 & \textbf{$>$99.9} & 53.1 & 100 & 100 & 100 & 100 & 100 & 100 & 100 & \textbf{$>$99.9} & 37.5 & 66.2 & \textbf{$>$99.9} & 70.7 & 100 \\
\bottomrule
\end{tabular}
\caption{Full results from the root seed (300 seconds). Bold: best of the five methods.}
\label{tab:full_root}
\end{sidewaystable}

\begin{sidewaystable}
\centering
\scriptsize
\setlength{\tabcolsep}{1.4pt}
\begin{tabular}{llrrrrrrrrrrrrrrrrrrrrr}
\toprule
& & & & & \multicolumn{6}{c}{\textbf{left-end progress} (\%)} & \multicolumn{6}{c}{\textbf{right-end progress} (\%)} & \multicolumn{6}{c}{\textbf{bracket closure} (\%)} \\
\cmidrule(lr){6-11} \cmidrule(lr){12-17} \cmidrule(lr){18-23}
\textbf{Instance} & \textbf{status} & $n$ & $m$ & \textbf{seed (s)} & \method{FWi} & \method{PUi} & \method{MP'} & \method{FWa} & \method{PUa} & \method{Gurobi} & \method{FWi} & \method{PUi} & \method{MP'} & \method{FWa} & \method{PUa} & \method{Gurobi} & \method{FWi} & \method{PUi} & \method{MP'} & \method{FWa} & \method{PUa} & \method{Gurobi} \\
\midrule
\texttt{fhnw-binschedule2} & open & 30{,}972 & 1 & 60.0 & 0 & 0 & \textbf{61.0} & 0 & 0 & 0 & 0 & 0 & \textbf{100} & 0 & 0 & 100 & 0 & 0 & \textbf{62.4} & 0 & 0 & 3.7 \\
\texttt{bppc6-06} & open & 3{,}920 & 2 & 60.0 & 0 & 0 & 0 & 0 & 0 & 0 & 0 & 0 & 0 & 0 & 0 & 0 & 0 & 0 & 0 & 0 & 0 & 0 \\
\texttt{bppc6-02} & hard & 4{,}782 & 2 & 60.0 & \textbf{50.0} & 0 & 0 & \textbf{50.0} & 0 & 0 & -- & -- & -- & -- & -- & -- & \textbf{50.0} & 0 & 0 & \textbf{50.0} & 0 & 0 \\
\texttt{mkc} & hard & 5{,}323 & 2 & 60.0 & 0 & 0 & 0 & 0 & 0 & 15.3 & 0 & 0 & 0 & 0 & 0 & $<$0.1 & 0 & 0 & 0 & 0 & 0 & 15.3 \\
\texttt{rvb-sub} & hard & 33{,}763 & 2 & 60.0 & 0 & 0 & \textbf{2.3} & 0 & 0.7 & 0 & 0 & 0 & 0 & 0 & 0 & 0 & 0 & 0 & \textbf{0.3} & 0 & 0.1 & 0 \\
\texttt{gmut-76-40} & open & 24{,}332 & 6 & 60.0 & 0 & 0 & 0 & 0 & 0 & $<$0.1 & 0 & 0 & 0 & 0 & 0 & 16.2 & 0 & 0 & 0 & 0 & 0 & 10.1 \\
\texttt{gmut-76-50} & open & 68{,}859 & 6 & 60.0 & 0 & 0 & 0 & 0 & 0 & $<$0.1 & 0 & 0 & 0 & 0 & 0 & 6.9 & 0 & 0 & 0 & 0 & 0 & 5.2 \\
\texttt{gmut-75-50} & hard & 68{,}859 & 6 & 60.0 & 0 & 0 & 0 & 0 & 0 & 28.2 & 0 & 0 & 0 & 0 & 0 & 11.0 & 0 & 0 & 0 & 0 & 0 & 20.1 \\
\texttt{core4284-1064} & open & 21{,}705 & 9 & 60.0 & 0 & 0 & 0 & 0 & 0 & 0 & 0 & \textbf{25.0} & 0 & 0 & \textbf{25.0} & 25.0 & 0 & \textbf{15.8} & 0 & 0 & \textbf{15.8} & 15.8 \\
\texttt{core2586-950} & open & 13{,}215 & 11 & 60.0 & 0 & 0 & 0 & 0 & 0 & 0 & 0 & \textbf{35.7} & 0 & 0 & \textbf{35.7} & 35.7 & 0 & \textbf{23.8} & 0 & 0 & \textbf{23.8} & 23.8 \\
\texttt{neos-4555749-wards} & open & 89{,}130 & 17 & 60.0 & 0 & 0 & 0 & 0 & \textbf{1.8} & 0 & 0 & 0 & 0 & 0 & 0 & 25.0 & 0 & 0 & 0 & 0 & \textbf{1.6} & 2.7 \\
\texttt{probportfolio} & hard & 300 & 20 & 60.0 & 0 & 0 & 0 & 0 & 0 & 10.9 & 0 & 0 & 0 & 0 & \textbf{12.0} & 67.1 & 0 & 0 & 0 & 0 & \textbf{3.4} & 27.0 \\
\texttt{assign1-10-4} & open & 520 & 52 & 60.0 & 0 & 0 & 0 & 0 & 0 & 7.1 & -- & -- & -- & -- & -- & -- & 0 & 0 & 0 & 0 & 0 & 7.1 \\
\texttt{neos-5261882-treska} & hard & 2{,}730 & 170 & 60.0 & 0 & 0 & \textbf{9.8} & 0 & 0 & 11.5 & 0 & 0 & 0 & 0 & 0 & $<$0.1 & 0 & 0 & \textbf{9.0} & 0 & 0 & 10.6 \\
\texttt{usAbbrv-8-25\_70} & hard & 1{,}681 & 631 & 60.0 & 0 & 0 & 0 & \textbf{1.7} & 0 & 31.2 & 0 & 0 & 0 & 0 & 0 & 0 & 0 & 0 & 0 & \textbf{1.6} & 0 & 29.4 \\
\texttt{siena1} & open & 11{,}775 & 1{,}966 & 60.0 & 0 & 0 & 0 & 0 & 0 & 0 & 0 & \textbf{87.5} & 0 & 0 & 0 & 82.9 & 0 & \textbf{87.3} & 0 & 0 & 0 & 82.7 \\
\texttt{lr1dr02vc05v8a-t360} & open & 18{,}645 & 2{,}165 & 60.0 & 0 & 0 & 0 & 0 & 0 & 2.1 & 0 & 0 & 0 & 0 & 0 & 18.6 & 0 & 0 & 0 & 0 & 0 & 18.4 \\
\texttt{set3-16} & open & 1{,}424 & 2{,}595 & 60.0 & 0 & 0 & 0 & 0 & 0 & 11.9 & 0.8 & 0.8 & 0.8 & 0.8 & 0.8 & 36.7 & 0.3 & 0.3 & 0.3 & 0.3 & 0.3 & 20.6 \\
\texttt{gasprod1-1} & open & 4{,}053 & 6{,}867 & 60.0 & 0 & 0 & 0 & 0 & 0 & 0 & 0 & 0 & 0 & 0 & 0 & $<$0.1 & 0 & 0 & 0 & 0 & 0 & $<$0.1 \\
\texttt{van} & hard & 192 & 12{,}289 & 60.0 & 0 & 0 & 0 & 0 & 0 & 0 & 89.2 & 99.1 & \textbf{99.5} & \textbf{99.5} & \textbf{99.5} & 99.5 & 87.9 & 97.7 & \textbf{98.1} & \textbf{98.1} & \textbf{98.1} & 98.1 \\
\texttt{neos-1423785} & open & 1{,}920 & 19{,}586 & 60.0 & 0 & 0 & 0 & 0 & 0 & 29.4 & 0 & 0 & 0 & 0 & 0 & 8.3 & 0 & 0 & 0 & 0 & 0 & 28.0 \\
\texttt{mas74} & easy & 150 & 1 & 5.0 & 0 & 0 & \textbf{80.7} & 50.6 & 52.2 & 100 & 0 & 0 & \textbf{$>$99.9} & \textbf{$>$99.9} & \textbf{$>$99.9} & $>$99.9 & 0 & 0 & \textbf{82.7} & 55.7 & 57.2 & $>$99.9 \\
\texttt{gmu-35-50} & easy & 1{,}914 & 5 & 5.0 & 0 & 0 & \textbf{17.9} & 15.6 & 15.1 & 18.7 & 0 & 0 & \textbf{100} & 16.3 & 0 & 57.7 & 0 & 0 & \textbf{76.5} & 16.1 & 4.3 & 46.6 \\
\texttt{neos5} & easy & 53 & 10 & 5.0 & 0 & 0 & 6.5 & \textbf{87.5} & 7.1 & 100 & -- & -- & -- & -- & -- & -- & 0 & 0 & 6.5 & \textbf{87.5} & 7.1 & 100 \\
\bottomrule
\end{tabular}
\caption{Full results from the time seed (300 seconds). Bold: best of the five methods.}
\label{tab:full_time}
\end{sidewaystable}

\end{appendices}
\end{document}